\documentclass[11pt,a4paper]{article}
\usepackage[T1]{fontenc}
\usepackage{lmodern}
\usepackage{amsmath,amssymb,amsthm,mathtools}
\usepackage{bbm}
\usepackage[a4paper,margin=29mm]{geometry}
\usepackage{microtype}
\usepackage{enumitem}
\usepackage{indentfirst}
\usepackage[hidelinks]{hyperref}
\hypersetup{pdftitle={Grothendieck Rings of Yetter-Drinfeld Modules over Fractional Infinite-Dimensional Taft Algebras},pdfauthor={Yiwei Zheng}}
\allowdisplaybreaks[2]
\numberwithin{equation}{section}
\newtheorem{theorem}{Theorem}[section]
\newtheorem{proposition}[theorem]{Proposition}
\newtheorem{lemma}[theorem]{Lemma}
\newtheorem{corollary}[theorem]{Corollary}
\theoremstyle{definition}

\theoremstyle{remark}
\newtheorem{remark}[theorem]{Remark}
\newtheorem{example}[theorem]{Example}
\newcommand{\Z}{\mathbb{Z}}
\newcommand{\Q}{\mathbb{Q}}
\newcommand{\C}{\mathbb{C}}
\newcommand{\id}{\operatorname{id}}
\newcommand{\Nil}{\operatorname{Nil}}
\newcommand{\Jac}{\operatorname{Jac}}
\newcommand{\rank}{\operatorname{rank}}
\newcommand{\Soc}{\operatorname{Soc}}
\newcommand{\YD}{\mathcal{YD}}
\newcommand{\e}{\mathbf e}
\newcommand{\rr}{\mathbf r}
\newcommand{\ssb}{\mathbf s}
\newcommand{\jj}{\mathbf j}
\newcommand{\kk}{\mathbf k}
\newcommand{\zero}{\mathbf 0}

\newcommand{\gbin}[2]{\begin{bmatrix}#1\\#2\end{bmatrix}}
\title{Grothendieck Rings of Yetter-Drinfeld Modules over Fractional Infinite-Dimensional Taft Algebras}
\author{Yiwei Zheng}
\date{}
\begin{document}
\maketitle
\begin{abstract}
Let $T$ be a fractional infinite-dimensional Taft Hopf
algebra over an algebraically closed field of characteristic
zero. By determining the composition factors of tensor
products of simple Yetter-Drinfeld modules, we give a
presentation of the Grothendieck ring of the finite-dimensional
Yetter-Drinfeld category over $T$. We prove that this ring
is non-Noetherian and has infinite Krull dimension.
We further determine its nilradical, show that it coincides
with the Jacobson radical, and compute its nilpotency index
and the ranks of its components.
\end{abstract}
\begingroup
\renewcommand{\thefootnote}{}
\makeatletter
\renewcommand{\@makefntext}[1]{\noindent#1}
\let\@footnotetext\H@@footnotetext
\makeatother
\endgroup

\section{Introduction}

Yetter-Drinfeld modules arise naturally in the study of
Hopf algebras, quantum groups and braided tensor categories
\cite{Yetter,RT,EGNO}. For finite-dimensional Hopf algebras,
the category of Yetter-Drinfeld modules is closely related
to the representation category of the Drinfeld double.
This connection provides an effective approach to the
classification of simple modules and the study of tensor
product decompositions. In particular, the representation
theory of Drinfeld doubles of Taft algebras was investigated
in \cite{Chen,EGST}, and explicit tensor product
decompositions were obtained in \cite{CMS}.

The Green ring and the Grothendieck ring of a tensor
category encode important information about its tensor
product structure. Chen, Van Oystaeyen and Zhang
\cite{CVZ} determined the Green rings of Taft algebras
in terms of generators and defining relations.
Li and Zhang \cite{LZ} extended this study to generalized
Taft algebras and investigated the nilpotent elements
and Jacobson radicals of their Green rings.
These investigations were further extended to pointed
rank one Hopf algebras of nilpotent and non-nilpotent
types in \cite{WLZ1,WLZ2}.
For Drinfeld doubles of Taft algebras, the Grothendieck
rings and Green rings were studied in \cite{ZWLC,SMLC},
respectively. More recently, Sun, Chen, Li and Zhang
\cite{SCLZ} determined the Grothendieck rings and
projective class rings of Drinfeld doubles of pointed
rank one Hopf algebras. These results motivate the
study of representation rings associated with
infinite-dimensional Hopf algebras.

Infinite-dimensional Taft algebras arise naturally
in the classification of prime Hopf algebras of
Gelfand-Kirillov dimension one; see \cite{BZ,WLD,Liu}.
Recent work of Zhen, Liu and Yu has established the
classification of simple Yetter-Drinfeld modules over
infinite-dimensional Taft algebras and generalized Liu
algebras \cite{ZLY,ZLY2}.
In \cite{Zheng}, all simple Yetter-Drinfeld modules
over a fractional infinite-dimensional Taft Hopf
algebra $T$ were classified, and first extensions
between finite-dimensional simple modules were
determined. In particular, the finite-dimensional
simple modules fall into two families: truncated
simple modules and cyclic simple modules.
The former are parametrized by discrete data, whereas
the latter depend additionally on a nonzero scalar
$\lambda$, the eigenvalue of $z^t$.

In this paper, we study the Grothendieck ring
$K_0(\mathcal C)$ of the category
$\mathcal C={}_T^T\YD_{\mathrm{fd}}$ of finite-dimensional
Yetter-Drinfeld modules over $T$.
We first determine the tensor product formulas involving
truncated simple modules. A factorization of these modules,
together with recurrence relations arising from tensor
products with elementary two-dimensional modules,
gives a presentation of the truncated Grothendieck subring.
For tensor products of two cyclic simple modules,
we establish a spectral decomposition and construct
a PBW basis for each spectral component.
This enables us to determine all simple composition
factors, including their multiplicities, and hence
to give a complete presentation of $K_0(\mathcal C)$.

We further investigate the ring-theoretic properties
of $K_0(\mathcal C)$.
Using a spectral character associated with the primitive
element $z$, we identify a quotient of $K_0(\mathcal C)$
with a subring of the group ring of the additive group
of the ground field. We prove that $K_0(\mathcal C)$
is not finitely generated as a $\Z$-algebra,
is non-Noetherian and has infinite Krull dimension.
By introducing a weight character and a joint character,
we determine its nilradical and show that it coincides
with its Jacobson radical. The latter argument uses the
extension property of characters with values in divisible
abelian groups \cite{Stacks}.
Moreover, we compute the ranks of the radical components
and prove that, although the radical has infinite rank
when $m>1$, its nilpotency index is finite and equals
$1+\#\{i:e_i>1\}$.

The paper is organized as follows.
Section 2 recalls some preliminaries on fractional
infinite-dimensional Taft algebras, Yetter-Drinfeld
modules and Grothendieck rings.
Section 3 determines the truncated Grothendieck subring.
Section 4 establishes the tensor product formulas
involving cyclic simple modules and gives a presentation
of the full Grothendieck ring.
Section 5 studies its spectral quotient, non-Noetherianity
and Krull dimension.
Section 6 determines its radical and the ranks of
the radical components.

\section{Preliminaries}

We recall the notation and results needed in the sequel.

\subsection{The Hopf algebra \texorpdfstring{$T$}{T}}

Throughout, let $\mathbbm{k}$ be an algebraically closed field
of characteristic zero. Let $m,t$ be positive integers,
$n=mt$, and $\underline m=(m_1,\ldots,m_\theta)$ a fraction
of $m$ \cite[Definition~3.1]{Liu}. Put
\[
e_i=\frac{m}{\gcd(m,m_i)},\qquad
m_0=\gcd(m_1,\ldots,m_\theta).
\]
By the fraction properties
\cite[Definition~3.1 and Remark~3.2]{Liu},
the $e_i$ are pairwise coprime, $\prod_i e_i=m$,
$\gcd(e_i,m_i)=1$, $e_i\mid m_j$ for $i\ne j$,
and $\gcd(m,m_0)=1$.
Moreover, the map
$(r_1,\ldots,r_\theta)\mapsto\sum_i r_im_i\pmod m$,
with $0\leq r_i<e_i$, is bijective.

Let $\xi$ be a primitive $n$th root of unity such that
$\xi^{e_im_i/m_0}$ is independent of $i$.
Set
\[
q_i=\xi^{-tm_i^2/m_0},\qquad
\omega=\xi^{e_1m_1/m_0}.
\]
Then $q_i$ and $\omega$ have orders $e_i$ and $t$,
respectively \cite[Sections~2.2--2.3]{Zheng}.
We use the notation $[r]_{q_i}=\sum_{s=0}^{r-1}q_i^s$
and the Gaussian binomial coefficients
$\gbin{s}{j}_{q_i}$ evaluated as polynomials
\cite[Section~2.3]{Zheng}.

Recall from \cite[Section~4.1, (4.1)]{Liu} that the
fractional infinite-dimensional Taft Hopf algebra
$T=T(\underline m,t,\xi)$ is generated by $g,y_i$
($1\leq i\leq\theta$), where $y_i=y_{m_i}$,
subject to
\begin{equation}\label{eq:T}
g^n=1,\quad y_ig=\xi^{m_i/m_0}gy_i,\quad
y_iy_j=y_jy_i,\quad y_i^{e_i}=y_j^{e_j}.
\end{equation}
Its Hopf algebra structure is given by
\[
\Delta(g)=g\otimes g,\qquad
\Delta(y_i)=1\otimes y_i+y_i\otimes g^{tm_i},
\]
$\varepsilon(g)=1$, $\varepsilon(y_i)=0$,
$S(g)=g^{-1}$ and $S(y_i)=-y_ig^{-tm_i}$.

Put $z=y_i^{e_i}$, which is independent of $i$. Then
\begin{equation}\label{eq:z}
\Delta(z)=1\otimes z+z\otimes1,\qquad
gz=\omega^{-1}zg,\qquad zy_i=y_iz.
\end{equation}
In particular, $z^t$ is central
\cite[Proposition~4.1]{Liu}.

Writing $y^{\rr}=\prod_{i=1}^{\theta}y_i^{r_i}$,
we have the PBW basis
\[
\{z^\ell y^{\rr}g^j:
\ell\geq0,\ 0\leq r_i<e_i,\ 0\leq j<n\}
\]
of $T$ \cite[(2.4)]{Zheng}.
We will use $g^{tm_i}y_j=y_jg^{tm_i}$ for $i\ne j$
and the following bijection onto $\Z/n\Z$
\cite[Lemma~2.3]{Zheng}:
\begin{equation}\label{eq:weights}
(\ell,\rr)\longmapsto
\frac{\ell e_1m_1+\sum_i r_im_i}{m_0}\pmod n,
\qquad
0\leq\ell<t,\quad 0\leq r_i<e_i.
\end{equation}
All inequalities between multi-indices are coordinatewise
unless otherwise specified.

\subsection{Yetter-Drinfeld modules over \texorpdfstring{$T$}{T}}

A left-left Yetter-Drinfeld $T$-module is a left
$T$-module and a left $T$-comodule $V$ satisfying
\[
\delta(hv)=h_{(1)}v_{(-1)}S(h_{(3)})
\otimes h_{(2)}v_{(0)}
\qquad(h\in T,\ v\in V),
\]
where $\delta(v)=v_{(-1)}\otimes v_{(0)}$
\cite[Definition~7.15.2]{EGNO}.
Denote by ${}_T^T\YD$ the category of Yetter-Drinfeld
$T$-modules and by $\mathcal C={}_T^T\YD_{\mathrm{fd}}$
its finite-dimensional subcategory.

For $V,W\in\mathcal C$, the tensor product structure
is given by
\begin{equation}\label{eq:tensor}
\begin{aligned}
g(v\otimes w)&=gv\otimes gw,\\
y_i(v\otimes w)&=v\otimes y_iw+y_iv\otimes g^{tm_i}w,\\
z(v\otimes w)&=zv\otimes w+v\otimes zw,\\
\delta(v\otimes w)&=v_{(-1)}w_{(-1)}
\otimes(v_{(0)}\otimes w_{(0)}).
\end{aligned}
\end{equation}
The braiding is given by
$v\otimes w\mapsto v_{(-1)}w\otimes v_{(0)}$
\cite[Section~2.1]{ZLY}.
The category $\mathcal C$ is abelian and braided,
with exact tensor products and finite-length objects.

Following \cite[Definition~2.13]{ZLY} and
\cite[Definition~3.1]{Zheng}, a nonzero element $v_0$
of a Yetter-Drinfeld module is called a standard
element of type $(a,b)$ if
\[
\delta(v_0)=g^a\otimes v_0,\qquad
gv_0=\xi^bv_0,\qquad a,b\in\Z/n\Z.
\]
Every nonzero Yetter-Drinfeld $T$-module contains
a standard element, and every simple module is
generated by such an element \cite[Lemma~3.2]{Zheng}.
When $t\mid a$, we regard $a/t$ as an element of $\Z/m\Z$.

Let $\mathbbm{k}v_0$ be the one-dimensional $\mathbbm{k}\langle g\rangle$-module
with $gv_0=\xi^bv_0$, equipped with coaction
$\delta(v_0)=g^a\otimes v_0$.
The induced Yetter-Drinfeld module
$M(a,b)=T\otimes_{\mathbbm{k}\langle g\rangle}\mathbbm{k}v_0$
has standard generator $v=1\otimes v_0$, coaction
$\delta(hv)=h_{(1)}g^aS(h_{(3)})\otimes h_{(2)}v$,
and basis
\[
\{z^\ell y^{\rr}v:\ell\geq0,\ 0\leq r_i<e_i\}
\]
\cite[Section~3, (3.1)--(3.2)]{Zheng}.
Every standard element of type $(a,b)$ induces a
Yetter-Drinfeld morphism from $M(a,b)$ sending $v$
to that element.

By \cite[Lemma~3.3]{Zheng}, for
$\ssb\in\mathbb N_0^\theta$, we have
\begin{equation}\label{eq:coact}
\delta(y^{\ssb}v)
=\sum_{\zero\leq\jj\leq\ssb}
C_{\ssb,\jj}(a,b)
y^{\jj}g^{a-t\sum_i s_im_i}\otimes y^{\ssb-\jj}v,
\end{equation}
where $C_{\ssb,\jj}(a,b)=\prod_i C^{(i)}_{s_i,j_i}(a,b)$
and
\begin{equation}\label{eq:C}
C^{(i)}_{s,j}(a,b)
=\gbin{s}{j}_{q_i}
\prod_{h=0}^{j-1}
\left(\xi^{btm_i}
-\xi^{-am_i/m_0+tm_i^2(s-j+h)/m_0}\right).
\end{equation}

For $t\mid a$, the first zero $d_i=d_i(a,b)$ is
determined by \cite[Lemma~3.4]{Zheng}
\begin{equation}\label{eq:firstzero}
1\leq d_i\leq e_i,\qquad
\frac at+bm_0\equiv m_i(d_i-1)\pmod{e_i}.
\end{equation}
Then $y_i^{d_i}v$ is standard of type
$(a-td_im_i,b-d_im_i/m_0)$.
In particular, by \eqref{eq:C} and \eqref{eq:firstzero},
for $1\leq s<e_i$,
\begin{equation}\label{eq:C1}
C^{(i)}_{s,1}(a,b)
=\xi^{btm_i}[s]_{q_i}(1-q_i^{d_i-s}).
\end{equation}
Moreover, $C^{(i)}_{s,j}(a,b)=0$ whenever
$d_i\leq s<e_i$ and $0\leq s-j<d_i$.

By \cite[Proposition~3.6 and Theorem~3.7]{Zheng},
every finite-dimensional simple Yetter-Drinfeld
$T$-module is isomorphic to one of the following
modules, with $t\mid a$:
\begin{equation}\label{eq:simplefamilies}
\begin{aligned}
V_0(a,b)&=M(a,b)/\sum_i T(y_i^{d_i}v),\\
V_\lambda(a,b)&=M(a,b)/(z^t-\lambda)M(a,b),
\qquad \lambda\in \mathbbm{k}^\times.
\end{aligned}
\end{equation}
These are the truncated and cyclic simple modules,
respectively, with bases
\[
\{y^{\rr}v_0:0\leq r_i<d_i\},
\qquad
\{z^\ell y^{\rr}v_0:0\leq\ell<t,\ 0\leq r_i<e_i\},
\]
where $v_0$ is the image of $v$.
Their dimensions are $\prod_i d_i$ and $n$,
respectively.

By \cite[Proposition~3.8]{Zheng}, distinct pairs
$(a,b)$ modulo $n$ give nonisomorphic truncated
simple modules, and
$V_\lambda(a,b)\cong V_\mu(a',b')$ if and only if
$\lambda=\mu$ and
\begin{equation}\label{eq:iso}
\begin{aligned}
a'&\equiv a-t\sum_{i\in J}d_im_i\pmod n,\\
b'&\equiv b-\frac{\ell e_1m_1+\sum_{i\in J}d_im_i}{m_0}
\pmod n
\end{aligned}
\end{equation}
for some $0\leq\ell<t$ and $J\subseteq\{i:d_i<e_i\}$.

By \cite[Lemma~4.1 and the proof of Theorem~4.2]{Zheng},
for every $V\in\mathcal C$, its coaction takes values
in the span of $z^\ell y^{\rr}g^a$ with $t\mid a$
in the first tensor factor, and
\begin{equation}\label{eq:zc}
\delta(zw)=(\id\otimes z)\delta(w),\qquad w\in V.
\end{equation}

By \cite[Lemma~3.5]{Zheng}, \eqref{eq:zc} also holds
on $M(a,b)$ when $t\mid a$.
If $w$ is standard of type $(a,b)$ and
$z^tw=\lambda w$ with $\lambda\ne0$,
then $Tw\cong V_\lambda(a,b)$ by the universal property
of $M(a,b)$ and \cite[Theorem~3.7]{Zheng}.

The $g$-action on the PBW basis is given by
\cite[(3.10)]{Zheng}
\begin{equation}\label{eq:gweight}
g(z^\ell y^{\rr}v_0)
=\xi^{b-(\ell e_1m_1+\sum_i r_im_i)/m_0}
z^\ell y^{\rr}v_0,
\end{equation}
where $\ell=0$ for truncated simple modules.
Thus every $g$-weight space of a cyclic simple module
is one-dimensional by \eqref{eq:weights}.
Since $e_1m_1/m_0$ generates the subgroup
$m\Z/n\Z$, \eqref{eq:iso} gives
\begin{equation}\label{eq:bmodm}
V_\lambda(a,b+m)\cong V_\lambda(a,b)
\qquad(\lambda\ne0).
\end{equation}

\subsection{Grothendieck rings}

The Grothendieck ring $K_0(\mathcal C)$ is generated
additively by the isomorphism classes $[V]$, subject
to $[E]=[U]+[W]$ for every short exact sequence
$0\to U\to E\to W\to0$, with multiplication
$[V][W]=[V\otimes W]$ and unit $[\mathbbm{k}]$
\cite[Definitions~1.5.8 and~4.5.2]{EGNO}.
It is free abelian on the simple isomorphism classes
and is commutative by the braiding.

The Green ring $r(\mathcal C)$ is defined similarly,
with only the relations $[V\oplus W]=[V]+[W]$
\cite[Section~2.1]{SMLC}. It is also commutative by the braiding.
There is a natural surjective ring homomorphism
$r(\mathcal C)\twoheadrightarrow K_0(\mathcal C)$.

For $\lambda\in \mathbbm{k}$, let $R_\lambda$ be the additive
subgroup generated by the simple classes
$[V_\lambda(a,b)]$. Then
\begin{equation}\label{eq:Rdecomp}
K_0(\mathcal C)
=R_0\oplus\bigoplus_{\lambda\in \mathbbm{k}^\times}R_\lambda.
\end{equation}
By \eqref{eq:tensor}, $R_0$ is a subring and
$R_0R_\lambda\subseteq R_\lambda$.

\section{The Grothendieck subring of truncated simple modules}
We determine the tensor products of truncated simple modules
and give a presentation of their Grothendieck subring $R_0$.
\subsection{One-dimensional modules and tensor factorization}
For $b\in\Z/n\Z$, put $L_b=V_0(-tbm_0,b)$ and $L=L_1$. By \eqref{eq:firstzero} and the fraction conditions, these are exactly the one-dimensional truncated simple modules. For every $i$ and $1\leq d_i\leq e_i$, let
$U_{i,d_i}=V_0(tm_i(d_i-1),0)$.
For $e_i>1$ put $X_i=U_{i,2}$. The first zeros of $U_{i,d_i}$ are $d_i$ in direction $i$ and $1$ in all other directions; thus its basis is $\{y_i^sv_0:0\leq s<d_i\}$, and $U_{i,1}\cong \mathbbm{k}$.

\begin{lemma}\label{lem:L}
 For any $b,c\in\Z/n\Z$ and $\lambda\in \mathbbm{k}$,
 \begin{equation}\label{eq:L}
 L_b\otimes L_c\cong L_{b+c},\qquad
 L_c\otimes V_\lambda(a,b)\cong V_\lambda(a-tcm_0,b+c).
 \end{equation}
 In particular, $L^{\otimes n}\cong \mathbbm{k}$.
\end{lemma}
\begin{proof}
By \eqref{eq:tensor}, the tensor product $L_b\otimes L_c$ is
one-dimensional of type $(-t(b+c)m_0,b+c)$. Hence
$L_b\otimes L_c\cong L_{b+c}$.
In particular, $L_c\otimes L_{-c}\cong \mathbbm{k}$, so tensoring with $L_c$
preserves simplicity.

Let $l_c$ and $v_0$ be standard elements of $L_c$ and
$V_\lambda(a,b)$, respectively. By \eqref{eq:tensor},
\[
\delta(l_c\otimes v_0)
=g^{a-tcm_0}\otimes(l_c\otimes v_0),\qquad
g(l_c\otimes v_0)=\xi^{b+c}(l_c\otimes v_0).
\]
Moreover, since $zL_c=0$, we have
\[
z^t(l_c\otimes v_0)=l_c\otimes z^tv_0
=\lambda(l_c\otimes v_0).
\]
Thus, by \cite[Theorem~3.7]{Zheng},
$L_c\otimes V_\lambda(a,b) \cong V_\lambda(a-tcm_0,b+c)$.
Finally, $L^{\otimes n}\cong L_n\cong \mathbbm{k}$.
\end{proof}

\begin{proposition}\label{prop:factor}
 If $d_i=d_i(a,b)$, then
 \begin{equation}\label{eq:factor}
 V_0(a,b)\cong L_b\otimes\bigotimes_{i=1}^{\theta}U_{i,d_i}.
 \end{equation}
\end{proposition}
\begin{proof}
For each $i$, let $v_{i,0}$ be a standard element of $U_{i,d_i}$.
Set $u_0=v_{1,0}\otimes\cdots\otimes v_{\theta,0}$.
By \eqref{eq:tensor}, $u_0$ is standard of type
$\left(t\sum_{i=1}^{\theta}m_i(d_i-1),0\right)$.
Since $y_jU_{i,d_i}=0$ for $j\ne i$, it follows from
\eqref{eq:tensor} that
\[
y^{\mathbf r}u_0\in \mathbbm{k}^\times
\left(y_1^{r_1}v_{1,0}\otimes\cdots\otimes
y_\theta^{r_\theta}v_{\theta,0}\right),
\qquad 0\leq r_i<d_i.
\]
Consequently,
\[
Tu_0=\bigotimes_{i=1}^{\theta}U_{i,d_i},\qquad
\dim Tu_0=\prod_{i=1}^{\theta}d_i,
\qquad y_i^{d_i}u_0=0.
\]

By \eqref{eq:firstzero} and the fraction conditions,
\[
\frac{a}{t}+bm_0
\equiv m_i(d_i-1)
\equiv \sum_{j=1}^{\theta}m_j(d_j-1)
\pmod{e_i}.
\]
Since the $e_i$ are pairwise coprime and
$\prod_{i=1}^{\theta}e_i=m$, we obtain
$a+tbm_0\equiv t\sum_{i=1}^{\theta}m_i(d_i-1)\pmod n$.
Thus $u_0$ is standard of type $(a+tbm_0,0)$, and the
universal property of $M(a+tbm_0,0)$ induces a surjection
$V_0(a+tbm_0,0)\twoheadrightarrow Tu_0$.
By \cite[Proposition~3.6]{Zheng}, both modules have
dimension $\prod_{i=1}^{\theta}d_i$, so
$V_0(a+tbm_0,0)\cong \bigotimes_{i=1}^{\theta}U_{i,d_i}$.
Applying Lemma \ref{lem:L} yields \eqref{eq:factor}.
\end{proof}

\subsection{Tensor products of elementary truncated simple modules}

The tensor products $X_i\otimes U_{i,d_i}$ yield the recurrence
and boundary relations for $R_0$.

\begin{theorem}\label{thm:recurrence}
Let $e_i>1$ and $1\leq d_i\leq e_i$.

\begin{enumerate}[label=\textup{(\roman*)},leftmargin=*]
\item If $d_i=1$, then $X_i\otimes U_{i,1}\cong X_i$.

\item If $2\leq d_i<e_i$, then
\begin{equation}\label{eq:recursionmodule}
X_i\otimes U_{i,d_i}
\cong U_{i,d_i+1}\oplus
(L_{-m_i/m_0}\otimes U_{i,d_i-1}).
\end{equation}

\item If $d_i=e_i$, then $P_i=X_i\otimes U_{i,e_i}$
is indecomposable of dimension $2e_i$, and
\begin{equation}\label{eq:Pclass}
[P_i]=2[L]^{-m_i/m_0}[U_{i,e_i-1}]
+1+[L]^{-e_im_i/m_0}.
\end{equation}
\end{enumerate}
\end{theorem}

\begin{proof}
Since $U_{i,1}\cong \mathbbm{k}$, part \textup{(i)} is immediate.
Assume that $2\leq d_i\leq e_i$. Choose standard elements
$v_0$ and $w_0$ of $X_i$ and $U_{i,d_i}$, respectively.
Write $v_1=y_iv_0$ and $w_s=y_i^sw_0$, where $w_s=0$
if $s\notin\{0,\ldots,d_i-1\}$.

By \eqref{eq:tensor},
\begin{align}
y_i(v_1\otimes w_s)
&=v_1\otimes w_{s+1},\nonumber\\
y_i^r(v_0\otimes w_s)
&=v_0\otimes w_{s+r}
+q_i^s[r]_{q_i}v_1\otimes w_{s+r-1}.
\label{eq:twoaction}
\end{align}
The last identity follows by induction. Moreover,
$y_j(X_i\otimes U_{i,d_i})=0$ for $j\ne i$.
Let $u_0=v_0\otimes w_0$, which is standard of type $(tm_id_i,0)$.

By \eqref{eq:coact} and \eqref{eq:C},
\begin{align*}
\delta(v_1\otimes w_0)
&=g^{tm_i(d_i-1)}\otimes(v_1\otimes w_0)
+(1-q_i)y_ig^{tm_i(d_i-1)}\otimes u_0,\\
\delta(v_0\otimes w_1)
&=g^{tm_i(d_i-1)}\otimes(v_0\otimes w_1)\\
&\quad+q_i(1-q_i^{d_i-1})
y_ig^{tm_i(d_i-1)}\otimes u_0.
\end{align*}
Since $1\leq d_i-1<e_i$, we have $[d_i-1]_{q_i}\ne0$.
Thus the element
\begin{equation}\label{eq:u1}
u_1=v_1\otimes w_0-
\frac{1}{q_i[d_i-1]_{q_i}}v_0\otimes w_1
\end{equation}
is standard of type $(tm_i(d_i-1),-m_i/m_0)$.
By \eqref{eq:twoaction}, $y_i^{d_i-1}u_1=0$.
For $0\leq r\leq d_i-2$, the coefficient of
$v_0\otimes w_{r+1}$ in $y_i^ru_1$ is
$-1/(q_i[d_i-1]_{q_i})$, so these powers are nonzero.
By \eqref{eq:firstzero}, the first zero of this type
in direction $i$ is $d_i-1$, and all the others are $1$.
These powers have distinct total degrees, where
$\deg(v_j\otimes w_s)=j+s$. Since $y_j$ acts as zero
for $j\ne i$ and $g$ acts diagonally on these powers,
they form a basis of $Tu_1$. Thus $\dim Tu_1=d_i-1$.
The universal property of the induced module, \cite[Theorem~3.7]{Zheng} and Lemma \ref{lem:L} yield
\begin{equation}\label{eq:Tu1}
Tu_1\cong L_{-m_i/m_0}\otimes U_{i,d_i-1}.
\end{equation}

\par\smallskip

\indent\textup{(ii)} Suppose that $2\leq d_i<e_i$.
By \eqref{eq:twoaction},
\[
y_i^{d_i}u_0=[d_i]_{q_i}v_1\otimes w_{d_i-1}\ne0,\qquad
y_i^{d_i+1}u_0=0.
\]
Hence $\dim Tu_0=d_i+1$, since its nonzero powers of $y_i$
have distinct total degrees. By \eqref{eq:firstzero}, the first zeros
of the type of $u_0$ are $d_i+1$ in direction $i$ and $1$ elsewhere.
The universal property and \cite[Theorem~3.7]{Zheng}
give $Tu_0\cong U_{i,d_i+1}$. Thus $Tu_0$ and $Tu_1$
are simple submodules of distinct dimensions. Hence
$Tu_0\cap Tu_1=0$ and $\dim(Tu_0\oplus Tu_1)=2d_i$.
Therefore $X_i\otimes U_{i,d_i}=Tu_0\oplus Tu_1$,
which gives \eqref{eq:recursionmodule}.

\par\smallskip

\indent\textup{(iii)} Suppose that $d_i=e_i$.
Since $g^{tm_ie_i}=1$, the element $u_0$ has type $(0,0)$.
By \eqref{eq:twoaction},
$y_i^{e_i}u_0=0$, $y_i^{e_i-1}u_0\ne0$ and $\dim Tu_0=e_i$.
As $q_i[e_i-1]_{q_i}=-1$, it follows from
\eqref{eq:u1} that $u_1=y_iu_0$. Hence
$Tu_1\subseteq Tu_0$, and \eqref{eq:Tu1} gives
the short exact sequence
\[
0\longrightarrow
L_{-m_i/m_0}\otimes U_{i,e_i-1}
\longrightarrow Tu_0
\longrightarrow \mathbbm{k}
\longrightarrow0.
\]
This sequence is nonsplit: every lift of $u_0+Tu_1$
is $u_0+x$ with $x\in Tu_1$, and
$y_i(u_0+x)=u_1+y_ix\ne0$ because $u_1\notin y_iTu_1$.

In $P_i/Tu_0$, the element $\overline{v_1\otimes w_0}$
is standard of type $(tm_i(e_i-1),-m_i/m_0)$.
By \eqref{eq:twoaction},
\[
\overline{v_0\otimes w_s}
=-[s]_{q_i}\overline{v_1\otimes w_{s-1}},
\qquad 1\leq s<e_i.
\]
Thus $P_i/Tu_0$ has basis
$\{\overline{v_1\otimes w_s}:0\leq s<e_i\}$
and is generated by $\overline{v_1\otimes w_0}$.
By \eqref{eq:firstzero}, the first zero in direction $i$
is $e_i-1$. Hence
$y_i^{e_i-1}\overline{v_1\otimes w_0} =\overline{v_1\otimes w_{e_i-1}}$
is standard of type $(0,-e_im_i/m_0)$ and is annihilated
by all $y_j$. Thus it spans a simple submodule isomorphic
to $L_{-e_im_i/m_0}$. The quotient has dimension $e_i-1$
and is generated by a standard element of type
$(tm_i(e_i-1),-m_i/m_0)$ annihilated by $y_i^{e_i-1}$.
By \cite[Theorem~3.7]{Zheng} and
Lemma \ref{lem:L}, we obtain a short exact sequence
\[
0\longrightarrow L_{-e_im_i/m_0}
\longrightarrow P_i/Tu_0
\longrightarrow L_{-m_i/m_0}\otimes U_{i,e_i-1}
\longrightarrow0.
\]
It is nonsplit: every lift of the standard generator
of the last term has the form
$\overline{v_1\otimes w_0}+c\,\overline{v_1\otimes w_{e_i-1}}$
with $c\in\mathbbm{k}$, and its image under $y_i^{e_i-1}$
is $\overline{v_1\otimes w_{e_i-1}}\ne0$.
The two exact sequences yield \eqref{eq:Pclass}.

It remains to prove that $P_i$ is indecomposable.
Let
\[
u=\sum_{s=0}^{e_i-1}
(\alpha_sv_0+\beta_sv_1)\otimes w_s
\]
be a standard element of $P_i$.
Comparing the coefficients of the terms of $y_i$-degree one
in $\delta(u)$ with second factors $v_1\otimes w_{s-1}$ and
$v_0\otimes w_{s-1}$, respectively, gives
\[
\begin{aligned}
\beta_s C^{(i)}_{s,1}(tm_i(e_i-1),0)&=0,\\
\alpha_sq_i C^{(i)}_{s,1}(tm_i(e_i-1),0)
+\beta_{s-1}(1-q_i)&=0,
\end{aligned}
\qquad 1\leq s<e_i.
\]
By \eqref{eq:C1},
\[
C^{(i)}_{s,1}(tm_i(e_i-1),0)
=[s]_{q_i}(1-q_i^{e_i-s})\ne0,
\qquad 1\leq s<e_i.
\]
Hence $\beta_s=0$ for $1\leq s<e_i$,
$\alpha_s=0$ for $2\leq s<e_i$, and
$\alpha_1=\beta_0$. Thus
$u=\alpha_0u_0+\beta_0u_1$.
Since $u_0$ and $u_1$ have distinct $g$-weights,
every standard element belongs to $\mathbbm{k}u_0$ or $\mathbbm{k}u_1$.
Every simple submodule is generated by a standard element
\cite[Lemma~3.2]{Zheng}. As $Tu_0$ is not simple whereas $Tu_1$
is simple, we have
$\operatorname{Soc}(P_i)=Tu_1 \cong L_{-m_i/m_0}\otimes U_{i,e_i-1}$.
Every nonzero direct summand of the finite-dimensional
module $P_i$ has a nonzero socle. Since $\Soc(P_i)$ is
simple, $P_i$ is indecomposable.

\end{proof}

\subsection{The truncated Grothendieck subring}

The preceding formulas yield a presentation of $R_0$.

For $e_i>1$, define the polynomials $F_{i,d_i}(L,X_i)$
recursively by
\begin{equation}\label{eq:F}
\begin{aligned}
F_{i,1}(L,X_i)&=1,\qquad F_{i,2}(L,X_i)=X_i,\\
F_{i,d_i+1}(L,X_i)&=X_iF_{i,d_i}(L,X_i)-L^{-m_i/m_0}F_{i,d_i-1}(L,X_i),
\end{aligned}
\end{equation}
where $2\leq d_i<e_i$. For $e_i=1$, the corresponding
polynomial factor is understood to be $1$.

For $e_i>1$, put
\begin{equation}\label{eq:G}
G_i(L,X_i)=X_iF_{i,e_i}(L,X_i)-2L^{-m_i/m_0}F_{i,e_i-1}(L,X_i)-1-L^{-e_im_i/m_0}.
\end{equation}
Here $L$ and $X_i$ are formal variables, and evaluation
at their classes in $R_0$ is denoted by
$F_{i,d_i}([L],[X_i])$.

\begin{theorem}\label{thm:R0}
The truncated Grothendieck subring $R_0$ satisfies
the following.

\begin{enumerate}[label=\textup{(\roman*)},leftmargin=*]
\item For any truncated simple Yetter-Drinfeld module
$V_0(a,b)$ with first zeros $d_i=d_i(a,b)$,
\begin{equation}\label{eq:truncpoly}
[V_0(a,b)]
=[L]^b\prod_{i=1}^{\theta}F_{i,d_i}([L],[X_i]).
\end{equation}

\item There is an isomorphism of rings
\begin{equation}\label{eq:R0}
R_0\cong
\Z[L^{\pm1},X_i:e_i>1]
\big/\bigl(L^n-1,\ G_i(L,X_i):e_i>1\bigr).
\end{equation}
In particular, $R_0$ is a free abelian group of rank $nm$.
\end{enumerate}
\end{theorem}

\begin{proof}
By Theorem \ref{thm:recurrence}, for $2\leq d_i<e_i$,
\[
[U_{i,d_i+1}]
=[X_i][U_{i,d_i}]
-[L]^{-m_i/m_0}[U_{i,d_i-1}].
\]
Using $[U_{i,1}]=1$ and $[U_{i,2}]=[X_i]$ for $e_i>1$,
we obtain $[U_{i,d_i}]=F_{i,d_i}([L],[X_i])$ for all $1\leq d_i\leq e_i$.
Hence Proposition \ref{prop:factor} yields
\eqref{eq:truncpoly}.

By Lemma \ref{lem:L}, $[L]^n=1$.
Moreover, \eqref{eq:Pclass} and \eqref{eq:G}
give $G_i([L],[X_i])=0$ for $e_i>1$.
It follows from \eqref{eq:truncpoly} that evaluation
induces a surjective ring homomorphism
\[
\Z[L^{\pm1},X_i:e_i>1]
\big/\bigl(L^n-1,\ G_i(L,X_i):e_i>1\bigr)
\twoheadrightarrow R_0.
\]

By induction on $d_i$, using \eqref{eq:F}
and Pascal's identity, we obtain
\begin{equation}\label{eq:Fexplicit}
F_{i,d_i}(L,X_i)
=\sum_{r=0}^{\lfloor(d_i-1)/2\rfloor}
(-1)^r\binom{d_i-1-r}{r}
L^{-rm_i/m_0}X_i^{d_i-1-2r}.
\end{equation}
In particular, $F_{i,d_i}(L,X_i)$ is monic of degree
$d_i-1$ in $X_i$. Thus, by \eqref{eq:G},
each $G_i(L,X_i)$ is monic of degree $e_i$ in $X_i$
and involves no $X_j$ for $j\ne i$.

Successive division by these monic polynomials over
$\Z[L^{\pm1}]/(L^n-1)$ shows that the source has
a free $\Z$-basis
\[
\left\{
L^b\prod_{i:e_i>1}X_i^{r_i}:
0\leq b<n,\quad 0\leq r_i<e_i
\right\}.
\]
Its rank is $n\prod_{i=1}^{\theta}e_i=nm$.
On the other hand, by \cite[Theorem~3.7 and Proposition~3.8]{Zheng},
the classes
$\{[V_0(a,b)]:0\leq a,b<n,\ t\mid a\}$
form a free $\Z$-basis of $R_0$.
Thus $\rank_\Z R_0=nm$. The kernel of the above
surjection is a subgroup of a free abelian group and has
rank zero; hence it is zero. Therefore the homomorphism
is an isomorphism.
\end{proof}

As a consequence, for any two truncated simple modules
$V_0(a,b)$ and $V_0(a',b')$, with first zeros
$d_i$ and $d_i'$, respectively, we have
\begin{equation}\label{eq:truncproduct}
[V_0(a,b)][V_0(a',b')]=[L]^{b+b'}\prod_{i=1}^{\theta}F_{i,d_i}([L],[X_i])F_{i,d_i'}([L],[X_i]).
\end{equation}
Using the relations in \eqref{eq:R0}, this product
can be expressed uniquely as an integral linear
combination of truncated simple classes.

\section{Tensor products and the Grothendieck ring}
We compute tensor products involving cyclic simple modules
and present the full Grothendieck ring $K_0(\mathcal C)$.

\subsection{Tensor products of truncated and cyclic simple modules}

We first compute $X_i\otimes V_\lambda(a,b)$ and then
apply the recurrence relations of Section~3 to obtain the general formula.

\begin{proposition}\label{prop:Xmixed}
Let $e_i>1$ and $\lambda\in \mathbbm{k}^\times$. Then in
$K_0(\mathcal C)$ we have
\begin{equation}\label{eq:Xmixed}
[X_i][V_\lambda(a,b)]
=[V_\lambda(a+tm_i,b)]
+[V_\lambda(a,b-m_i/m_0)].
\end{equation}
\end{proposition}

\begin{proof}
Let $v_0$ and $w_0$ be standard elements of $X_i$
and $V_\lambda(a,b)$, respectively, and put
$v_1=y_iv_0$ and $w_1=y_iw_0$.
Since $zX_i=0$, \eqref{eq:tensor} shows that
$z^t$ acts as $\lambda\id$ on $X_i\otimes V_\lambda(a,b)$.
The element $u_0=v_0\otimes w_0$ is standard of type
$(a+tm_i,b)$, so the induced-module construction and
\cite[Theorem~3.7]{Zheng} give
$Tu_0\cong V_\lambda(a+tm_i,b)$.

By \eqref{eq:tensor},
\[
y_iu_0=v_0\otimes w_1+\xi^{btm_i}v_1\otimes w_0.
\]
Since $w_1\ne0$ and every $g$-weight space of $Tu_0$
is one-dimensional, its weight space corresponding to
$\xi^{b-m_i/m_0}$ is $\mathbbm{k}(y_iu_0)$.
Thus $v_1\otimes w_0\notin Tu_0$.
Moreover, \eqref{eq:coact}, \eqref{eq:C} and
\eqref{eq:tensor} give
\[
\delta(v_1\otimes w_0)
=g^a\otimes(v_1\otimes w_0)
 +(1-q_i)y_ig^a\otimes u_0.
\]
Hence its nonzero image in
$(X_i\otimes V_\lambda(a,b))/Tu_0$ is standard of type
$(a,b-m_i/m_0)$. Since $z^t$ acts as $\lambda\id$ on
the quotient, this image generates a simple submodule isomorphic to
$V_\lambda(a,b-m_i/m_0)$. Since this submodule and the
whole quotient both have dimension $n$, they coincide.
Consequently, there is a short exact sequence
\[
0\longrightarrow V_\lambda(a+tm_i,b)
\longrightarrow X_i\otimes V_\lambda(a,b)
\longrightarrow V_\lambda(a,b-m_i/m_0)
\longrightarrow0,
\]
which yields \eqref{eq:Xmixed}.
\end{proof}

\begin{theorem}\label{thm:mixed}
Let $V_0(a,b)$ and $V_\lambda(a',b')$ be truncated and
cyclic simple Yetter-Drinfeld modules, respectively,
where $\lambda\ne0$. Let $d_i=d_i(a,b)$. Then
\begin{equation}\label{eq:mixed}
[V_0(a,b)][V_\lambda(a',b')]
=\sum_{s_1=0}^{d_1-1}\cdots\sum_{s_\theta=0}^{d_\theta-1}
\left[V_\lambda\left(a+a'-t\sum_i s_im_i,\,b+b'-\frac{\sum_i s_im_i}{m_0}\right)\right].
\end{equation}
In particular, the composition length of
$V_0(a,b)\otimes V_\lambda(a',b')$ is
$\prod_{i=1}^{\theta}d_i$.
\end{theorem}

\begin{proof}
We first show that, for every cyclic simple module
$V_\lambda(a',b')$ and $1\leq d_i\leq e_i$,
\begin{equation}\label{eq:Umixed}
[U_{i,d_i}][V_\lambda(a',b')]
=\sum_{r=0}^{d_i-1}
\left[V_\lambda\left(
a'+tm_i(d_i-1-r),b'-\frac{rm_i}{m_0}
\right)\right].
\end{equation}
For $d_i=1$, this is clear since $U_{i,1}\cong \mathbbm{k}$;
this is the only case when $e_i=1$.
If $e_i>1$, the case $d_i=2$ follows from
\eqref{eq:Xmixed}, since $U_{i,2}=X_i$.

Suppose that \eqref{eq:Umixed} holds for $d_i$
and $d_i-1$, where $2\leq d_i<e_i$.
By \eqref{eq:recursionmodule},
\[
[U_{i,d_i+1}]
=[X_i][U_{i,d_i}]
-[L]^{-m_i/m_0}[U_{i,d_i-1}].
\]
Using the induction hypothesis, \eqref{eq:Xmixed}
and Lemma \ref{lem:L}, we obtain
\begin{align*}
[U_{i,d_i+1}][V_\lambda(a',b')]
&=[X_i][U_{i,d_i}][V_\lambda(a',b')]\\
&\quad-[L]^{-m_i/m_0}[U_{i,d_i-1}][V_\lambda(a',b')]\\
&=\left(\sum_{r=0}^{d_i-1}+\sum_{r=1}^{d_i}-\sum_{r=1}^{d_i-1}\right)
\left[V_\lambda\left(a'+tm_i(d_i-r),b'-\frac{rm_i}{m_0}\right)\right]\\
&=\sum_{r=0}^{d_i}\left[V_\lambda\left(
a'+tm_i(d_i-r),b'-\frac{rm_i}{m_0}\right)\right].
\end{align*}
This proves \eqref{eq:Umixed} by induction.

By Proposition \ref{prop:factor},
$[V_0(a,b)]=[L]^b\prod_{i=1}^{\theta}[U_{i,d_i}]$.
Repeated application of \eqref{eq:Umixed} gives
\begin{align*}
[V_0(a,b)][V_\lambda(a',b')]
&=[L]^b\sum_{s_1=0}^{d_1-1}\cdots\sum_{s_\theta=0}^{d_\theta-1}
\left[V_\lambda\left(a'+t\sum_i m_i(d_i-1-s_i),\,b'-\frac{\sum_i s_im_i}{m_0}\right)\right].
\end{align*}
Since
$a+tbm_0\equiv
t\sum_{i=1}^{\theta}m_i(d_i-1)\pmod n$,
the desired formula \eqref{eq:mixed} follows
from Lemma \ref{lem:L}.
The length assertion follows by counting the summands
in \eqref{eq:mixed}, with multiplicity.
\end{proof}

\subsection{Tensor products of two cyclic simple modules}

We compute the composition factors of two cyclic simple modules
by decomposing their tensor product into spectral components.

Let $V_\lambda(a,b)$ and $V_\mu(a',b')$ be cyclic simple
modules with respective standard elements $v_0$ and $w_0$,
where $\lambda\mu\ne0$. Choose $\alpha^t=\lambda$ and
$\beta^t=\mu$. Since $z^t$ acts by a nonzero scalar on
each module and $\operatorname{char}\mathbbm{k}=0$, the action of
$z$ is diagonalizable. By \eqref{eq:z}, $g$ cyclically
permutes the eigenspaces of $z$ in each module.
Hence the eigenvalues of $z$ on $V_\lambda(a,b)$ and
$V_\mu(a',b')$ are $\alpha\omega^\ell$ and
$\beta\omega^\ell$, respectively, for $0\leq\ell<t$,
each with multiplicity $m$.

For $0\leq j<t$, put
\begin{equation}\label{eq:Uj}
U_j=\bigoplus_{\ell=0}^{t-1}\ker(z-\alpha\omega^\ell)\otimes\ker(z-\beta\omega^{\ell+j}),
\qquad \nu_j=(\alpha+\beta\omega^j)^t,
\end{equation}
where the two kernels are taken in $V_\lambda(a,b)$
and $V_\mu(a',b')$, respectively.

\begin{lemma}\label{lem:spectral}
Each $U_j$ is a Yetter-Drinfeld submodule, and
\begin{equation}\label{eq:Ujdecomp}
V_\lambda(a,b)\otimes V_\mu(a',b')
=\bigoplus_{j=0}^{t-1}U_j,
\qquad \dim U_j=nm.
\end{equation}
Moreover,
\begin{equation}\label{eq:Ujkernel}
U_j=\ker\left(
1\otimes z-\frac{\beta\omega^j}{\alpha}(z\otimes1)
\right),
\qquad z^t|_{U_j}=\nu_j\id_{U_j}.
\end{equation}
There exists a unique $j$ with $\nu_j=0$ if and only if
$\mu=(-1)^t\lambda$, in which case $zU_j=0$.
\end{lemma}

\begin{proof}
By the eigenspace decompositions of the two tensor factors,
\eqref{eq:Ujdecomp} follows immediately from \eqref{eq:Uj}.
By \eqref{eq:z}, $g$ simultaneously shifts the two
eigenvalue indices by one. Since $y_i$ and $g^{tm_i}$
commute with $z$, it follows from \eqref{eq:tensor}
that each $U_j$ is a $T$-submodule.
Moreover, by \eqref{eq:zc}, every eigenspace of $z$
in either factor is a subcomodule.
Hence each $U_j$ is a Yetter-Drinfeld submodule.

On $\ker(z-\alpha\omega^\ell)\otimes
\ker(z-\beta\omega^r)$, the operator
$1\otimes z-(\beta\omega^j/\alpha)(z\otimes1)$
acts as the scalar $\beta(\omega^r-\omega^{\ell+j})$,
which vanishes precisely when $r\equiv\ell+j\pmod t$.
This proves the kernel equality in \eqref{eq:Ujkernel}.
Consequently, by \eqref{eq:tensor}, for $u\in U_j$,
\begin{equation}\label{eq:zUj}
zu=\frac{\alpha+\beta\omega^j}{\alpha}(z\otimes1)u.
\end{equation}
Since $z\otimes1$ preserves $U_j$ and $\alpha^t=\lambda$,
we obtain $z^tu=(\alpha+\beta\omega^j)^tu=\nu_ju$.

Finally, $\nu_j=0$ if and only if
$\beta\omega^j=-\alpha$. Such a $j$ exists uniquely
if and only if $\mu=(-1)^t\lambda$, and in this case
$zU_j=0$ by \eqref{eq:zUj}.
\end{proof}

To determine the composition factors of the component
with $\nu_j=0$, we first consider the following induced
quotient.

\begin{lemma}\label{lem:inducedzero}
Let $t\mid a$ and let $v$ be the standard generator
of $M(a,b)$. Put $d_i=d_i(a,b)$.
Then $M(a,b)/T(zv)$ is a Yetter-Drinfeld module
of dimension $m$, whose composition factors,
with multiplicity, are
\begin{equation}\label{eq:zeroinduced}
V_0\left(
a-t\sum_{i\in J}d_im_i,\,
b-\frac{\sum_{i\in J}d_im_i}{m_0}
\right),
\qquad J\subseteq\{i:d_i<e_i\}.
\end{equation}
\end{lemma}

\begin{proof}
By \eqref{eq:zc} and \eqref{eq:gweight}, $zv$ is
standard, so $T(zv)$ is a Yetter-Drinfeld submodule.
Since $z$ is normal in $T$, we have $T(zv)=zM(a,b)$.
It follows from the PBW basis of $M(a,b)$ that the
quotient has basis
$\{y^{\rr}\bar v:0\leq r_i<e_i\}$,
and hence dimension $m$.

For $0\leq p\leq\theta+1$, put
\[
W_p=\operatorname{span}_{\mathbbm{k}}
\left\{
y^{\rr}\bar v:
\#\{i:r_i\geq d_i\}\geq p
\right\},
\]
where $0\leq r_i<e_i$.
The action of $y_i$ can only enlarge the set
$\{i:r_i\geq d_i\}$ or annihilate the vector,
whereas the nonzero coaction terms preserve this set
by the vanishing property following \eqref{eq:C1}.
Since each PBW vector is a $g$-weight vector, we obtain
a filtration by Yetter-Drinfeld submodules
\[
0=W_{\theta+1}\subseteq W_\theta
\subseteq\cdots\subseteq W_0=M(a,b)/T(zv).
\]

For each $J\subseteq\{i:d_i<e_i\}$ with $\#J=p$,
the images of the PBW vectors satisfying
$0\leq r_i<d_i$ for $i\notin J$ and $d_i\leq r_i<e_i$ for $i\in J$
span a Yetter-Drinfeld direct summand of
$W_p/W_{p+1}$. This summand is generated by the
image of $\prod_{i\in J}y_i^{d_i}\bar v$,
which, by \eqref{eq:coact} and \eqref{eq:gweight},
is standard of the type in \eqref{eq:zeroinduced}.

For this type, the expression $a/t+bm_0$ in
\eqref{eq:firstzero} is replaced by
$a/t+bm_0-2\sum_{i\in J}d_im_i$.
Since $e_i\mid m_k$ for $k\ne i$, its first zeros are
$d_i$ for $i\notin J$ and $e_i-d_i$ for $i\in J$.
The corresponding powers of $y_i$ annihilate the
generator in $W_p/W_{p+1}$, since their images
either belong to $W_{p+1}$ or vanish by $z=0$.
Moreover, the dimension of this summand is
$\prod_{i\notin J}d_i\prod_{i\in J}(e_i-d_i)$.
Hence the universal property of the induced module and
\cite[Theorem~3.7]{Zheng} identify
this summand with the corresponding truncated
simple module in \eqref{eq:zeroinduced}.
The assertion follows.
\end{proof}

We now determine the composition factors of all
the spectral components $U_j$.

\begin{theorem}\label{thm:cyclic}
Let $d_i=d_i(a,b)$ and $d_i'=d_i(a',b')$.
For each multi-index $\ssb$ with $0\leq s_i<e_i$,
let $d_i''$ be determined by
\begin{equation}\label{eq:dpp}
d_i''\equiv d_i+d_i'-1-2s_i\pmod{e_i},
\qquad 1\leq d_i''\leq e_i.
\end{equation}
Then the following hold.

\begin{enumerate}[label=\textup{(\roman*)},leftmargin=*]

\item If $\nu_j\ne0$, then
\begin{equation}\label{eq:nonzero}
[U_j]=\sum_{s_1=0}^{e_1-1}\cdots
\sum_{s_\theta=0}^{e_\theta-1}
\left[V_{\nu_j}\left(
a+a'-t\sum_i s_im_i,\,
b+b'-\frac{\sum_i s_im_i}{m_0}
\right)\right].
\end{equation}
In particular, the composition length of $U_j$ is $m$.

\item If $\nu_j=0$, then
\begin{equation}\label{eq:zeroformula}
\begin{aligned}
[U_j]&=\sum_{\ell=0}^{t-1}
\sum_{s_1=0}^{e_1-1}\cdots
\sum_{s_\theta=0}^{e_\theta-1}
2^{\#\{i:d_i''<e_i\}}\\
&\cdot\left[V_0\left(
a+a'-t\sum_i s_im_i,\,
b+b'-\frac{\ell e_1m_1+\sum_i s_im_i}{m_0}
\right)\right].
\end{aligned}
\end{equation}
The truncated simple modules indexed by $(\ell,\ssb)$
in \eqref{eq:zeroformula} are pairwise nonisomorphic.

\end{enumerate}
\end{theorem}

\begin{proof}
For $0\leq s_i<e_i$, put
\begin{equation}\label{eq:uj}
u_{j,\ssb}
=\frac{1}{t\mu}\sum_{\ell=0}^{t-1}
\left(\frac{\beta\omega^j}{\alpha}\right)^\ell
z^\ell v_0\otimes z^{t-\ell}y^{\ssb}w_0.
\end{equation}
For eigenvectors $v,w$ satisfying
$zv=\alpha\omega^p v$ and $zw=\beta\omega^r w$,
replacing $v_0$ and $y^{\ssb}w_0$ in the right-hand
side of \eqref{eq:uj} by $v$ and $w$, respectively,
gives
\[
\frac1t\sum_{\ell=0}^{t-1}\omega^{\ell(p+j-r)}v\otimes w
=
\begin{cases}
v\otimes w,&r\equiv p+j\pmod t,\\
0,&\text{otherwise}.
\end{cases}
\]
Thus $u_{j,\ssb}$ is the $U_j$-component of
$v_0\otimes y^{\ssb}w_0$. In particular,
$u_{j,\ssb}\in U_j$ and
$\sum_{j=0}^{t-1}u_{j,\ssb}=v_0\otimes y^{\ssb}w_0$.

Since the projections associated with \eqref{eq:Ujdecomp}
are Yetter-Drinfeld morphisms, it follows from
\eqref{eq:gweight}, \eqref{eq:coact} and \eqref{eq:tensor}
that $gu_{j,\ssb}=\xi^{b+b'-\sum_i s_im_i/m_0}u_{j,\ssb}$
and
\begin{equation}\label{eq:duj}
\delta(u_{j,\ssb})
=\sum_{\zero\leq\kk\leq\ssb}
C_{\ssb,\kk}(a',b')
\xi^{-a\sum_i k_im_i/m_0}
y^{\kk}g^{a+a'-t\sum_i s_im_i}
\otimes u_{j,\ssb-\kk},
\end{equation}
where we use
$g^ay^{\kk}=\xi^{-a\sum_i k_im_i/m_0}y^{\kk}g^a$.

We claim that
\begin{equation}\label{eq:Ujbasis}
\left\{
(z^\ell\otimes1)y^{\rr}u_{j,\ssb}:
0\leq\ell<t,\quad 0\leq r_i,s_i<e_i
\right\}
\end{equation}
is a basis of $U_j$. Clearly, these vectors belong
to $U_j$. In their PBW expansions, retain only the terms with
zero reduced $z$-degree in the second factor.
The coefficient of
$z^\ell y^{\rr}v_0\otimes y^{\ssb}w_0$ is
\[
\frac1t\prod_{i=1}^{\theta}
\xi^{b'tm_ir_i}q_i^{r_is_i},
\]
obtained from the term with summation index $0$ in
\eqref{eq:uj} by letting every $y_i$ act on the first
factor. No other term contributes to this PBW tensor:
if a positive number of $y_i$'s act on the second
factor, the first-factor multi-index is strictly smaller
than $\rr$; if none acts on the second factor, a nonzero
summation index leaves a positive reduced $z$-degree
there. Ordering the basis vectors by $\sum_i r_i$,
we therefore obtain a triangular coefficient matrix
with nonzero diagonal entries. Hence the vectors in \eqref{eq:Ujbasis} are
linearly independent and form a basis of $U_j$,
since their number is $tm^2=\dim U_j$.

For each fixed $\ssb$, the $T$-submodule
$\sum_{\ell=0}^{t-1}T((z^\ell\otimes1)u_{j,\ssb})$
is spanned by the vectors in \eqref{eq:Ujbasis} with
this fixed index. This follows from the PBW relations,
the $g$-weights of its generators, \eqref{eq:zUj}, and
$z^t\otimes1=\lambda\id$.
Order the multi-indices $\ssb$ lexicographically and
take the cumulative sums of these $T$-submodules.
Every term with $\kk\ne\zero$ in \eqref{eq:duj}
has a smaller multi-index in the second factor, so
\eqref{eq:zc} and the
Yetter-Drinfeld compatibility show that these cumulative
sums are Yetter-Drinfeld submodules.
By \eqref{eq:Ujbasis}, each successive quotient has
dimension $n$, with basis given by the images of the
vectors with the newly added index $\ssb$.
The images of $(z^\ell\otimes1)u_{j,\ssb}$ are standard
elements of types
\begin{equation}\label{eq:zerotype}
\left(a+a'-t\sum_i s_im_i,\,
b+b'-\frac{\ell e_1m_1+\sum_i s_im_i}{m_0}\right).
\end{equation}
By \eqref{eq:firstzero}, their first zeros are precisely
$d_i''$ in \eqref{eq:dpp}, since $m\mid e_1m_1$
and $e_i\mid m_k$ for $k\ne i$.

\par\smallskip

\indent\textup{(i)} Suppose that $\nu_j\ne0$.
By \eqref{eq:zUj}, we have
$(z^\ell\otimes1)u
=(\alpha/(\alpha+\beta\omega^j))^\ell z^\ell u$
for $u\in U_j$. Thus each successive quotient is
generated by the image of $u_{j,\ssb}$, which is
standard of the type in \eqref{eq:zerotype} with
$\ell=0$. Since $z^t=\nu_j\id$ on $U_j$,
the induced-module construction and \cite[Theorem~3.7]{Zheng} identify
this quotient with the corresponding cyclic simple
module in \eqref{eq:nonzero}.
There are $m$ such quotients, proving \eqref{eq:nonzero}
and the length assertion.

\par\smallskip

\indent\textup{(ii)} Suppose that $\nu_j=0$.
By Lemma \ref{lem:spectral}, $zU_j=0$.
In each successive quotient, the images of
$(z^\ell\otimes1)u_{j,\ssb}$ are standard elements of
the respective types in \eqref{eq:zerotype}.
Since $z^\ell\otimes1$ commutes with the diagonal
$y_i$-actions and $y_i^{e_i}=z=0$, the submodule
generated by each of these elements has basis
\[
\left\{
\overline{(z^\ell\otimes1)y^{\rr}u_{j,\ssb}}:
0\leq r_i<e_i
\right\},
\qquad 0\leq\ell<t.
\]
These are Yetter-Drinfeld submodules because their
generators are standard. The displayed bases are
disjoint parts of the quotient basis, so the quotient
is their direct sum, with each summand of dimension $m$.
By the universal property and dimension comparison,
each summand is isomorphic to $M(a'',b'')/T(zv)$, where
$(a'',b'')$ is the corresponding type in
\eqref{eq:zerotype}.
By Lemma \ref{lem:inducedzero}, the composition factors
of each such submodule have types obtained from
\eqref{eq:zerotype} by replacing $\sum_i s_im_i$ with
$\sum_i s_im_i+\sum_{i\in J}d_i''m_i$, where
$J\subseteq\{i:d_i''<e_i\}$.

For each such $J$, choose $0\leq s_i'<e_i$ with
$s_i'=s_i$ for $i\notin J$ and
$s_i'\equiv s_i+d_i''\pmod{e_i}$ for $i\in J$.
Choose $0\leq\ell'<t$ such that
\[
\ell'\equiv\ell+\sum_{i\in J}
\frac{s_i+d_i''-s_i'}{e_i}\pmod t.
\]
Since $m\mid e_im_i$ and
$e_im_i/m_0\equiv e_1m_1/m_0\pmod n$,
the resulting type is precisely \eqref{eq:zerotype}
with $(\ell,\ssb)$ replaced by $(\ell',\ssb')$.
By \eqref{eq:dpp}, for each $i\in J$ the coordinate map
$s_i'\equiv d_i+d_i'-1-s_i\pmod{e_i}$ is an involution
which replaces $d_i''$ by $e_i-d_i''$ and thus preserves
the condition $d_i''<e_i$. For fixed $\ssb$ and $J$,
the transformation $\ell\mapsto\ell'$ is a translation
modulo $t$. Hence, for each fixed $J$, the above
transformation is a bijection on the labels satisfying
$d_i''<e_i$ for all $i\in J$.
Consequently, each target label occurs once for every
subset $J$ of its set $\{i:d_i''<e_i\}$, giving
multiplicity $2^{\#\{i:d_i''<e_i\}}$.
By \eqref{eq:weights}, distinct labels $(\ell,\ssb)$
yield distinct second coordinates modulo $n$, so the
corresponding truncated simple modules are pairwise
nonisomorphic by \cite[Proposition~3.8]{Zheng}.
This proves \eqref{eq:zeroformula}.
\end{proof}

\begin{corollary}\label{cor:mult}
Suppose that $\nu_j\ne0$. Two summands indexed by
$\ssb$ and $\ssb'$ in \eqref{eq:nonzero} are
isomorphic if and only if, for each $i$,
\begin{equation}\label{eq:cyclicfactoriso}
s_i'=s_i
\quad\text{or}\quad
s_i+s_i'\equiv d_i+d_i'-1\pmod{e_i}.
\end{equation}
In particular, the multiplicity of the simple
isomorphism class indexed by $\ssb$ in $U_j$ is
$2^{\#\{i:d_i''<e_i\}}$, where $d_i''$ is given
by \eqref{eq:dpp}.
\end{corollary}

\begin{proof}
By \eqref{eq:iso} and the fraction properties,
two summands in \eqref{eq:nonzero} are isomorphic
if and only if, for each $i$,
$s_i'\equiv s_i$ or $s_i+d_i''\pmod{e_i}$.
Indeed, the first congruence in \eqref{eq:iso}
determines these shifts, while the remaining
difference in the second congruence is absorbed
by the $z^\ell$-shift.

By \eqref{eq:dpp}, we have
$s_i+d_i''\equiv d_i+d_i'-1-s_i\pmod{e_i}$,
which gives \eqref{eq:cyclicfactoriso}.
The two choices coincide if and only if $d_i''=e_i$.
Hence each direction contributes one choice when
$d_i''=e_i$ and two choices otherwise, giving
the required multiplicity.
\end{proof}

By \eqref{eq:Ujdecomp} and Theorem \ref{thm:cyclic},
the product of any two cyclic simple classes is given by
\begin{equation}\label{eq:cyclicproduct}
[V_\lambda(a,b)][V_\mu(a',b')]
=\sum_{j=0}^{t-1}[U_j],
\end{equation}
where $[U_j]$ is determined by \eqref{eq:nonzero}
or \eqref{eq:zeroformula}.
Different choices of $\alpha$ and $\beta$ merely
permute the components $U_j$ and their associated
parameters $\nu_j$.
Equal values of $\nu_j$ are retained with multiplicity.

\subsection{A presentation of the Grothendieck ring}

We now give a presentation of the Grothendieck ring
$K_0(\mathcal C)$.

\begin{theorem}\label{thm:fullpresentation}
The commutative ring $K_0(\mathcal C)$ is generated by
$[L]$, $[X_i]$ for $e_i>1$, and $[V_\lambda(a,b)]$
for $\lambda\in \mathbbm{k}^\times$, with one generator for
each cyclic simple isomorphism class determined by
\eqref{eq:iso}, subject to the following defining relations.
Every cyclic symbol occurring below denotes the generator
of its isomorphism class under \eqref{eq:iso}.

\begin{enumerate}[label=\textup{(\roman*)},leftmargin=*]

\item $[L]^n=1$ and $G_i([L],[X_i])=0$ for $e_i>1$.

\item For $\lambda\in \mathbbm{k}^\times$,
\begin{align*}
[L][V_\lambda(a,b)]
&=[V_\lambda(a-tm_0,b+1)],\\
[X_i][V_\lambda(a,b)]
&=[V_\lambda(a+tm_i,b)]
+[V_\lambda(a,b-m_i/m_0)],
\qquad e_i>1.
\end{align*}

\item For $\lambda,\mu\in \mathbbm{k}^\times$, the product
$[V_\lambda(a,b)][V_\mu(a',b')]$ is given by
\eqref{eq:cyclicproduct}, where $[U_j]$ is expressed
by \eqref{eq:nonzero} or \eqref{eq:zeroformula},
and each truncated simple class is replaced by
the corresponding polynomial in \eqref{eq:truncpoly}.

\end{enumerate}
\end{theorem}

\begin{proof}
By Theorem \ref{thm:R0}, Lemma \ref{lem:L},
Proposition \ref{prop:Xmixed} and
Theorem \ref{thm:cyclic}, the above relations
hold in $K_0(\mathcal C)$.
Moreover, \eqref{eq:truncpoly} shows that every
truncated simple class is generated by $[L]$ and
$[X_i]$ for $e_i>1$.
Thus evaluation induces a surjective ring homomorphism
from the presented ring to $K_0(\mathcal C)$.

Relation \textup{(iii)} reduces every monomial
to a linear combination of monomials containing
at most one cyclic generator.
Relation \textup{(ii)}, together with $[L]^n=1$,
eliminates all truncated generators multiplying
a cyclic generator.
By relation \textup{(i)} and Theorem \ref{thm:R0},
the remaining pure truncated polynomials are
integral linear combinations of
\[
[L]^b\prod_{i=1}^{\theta}F_{i,d_i}([L],[X_i]),
\qquad 0\leq b<n,\quad 1\leq d_i\leq e_i.
\]
Consequently, the presented ring is additively
spanned by these elements and the chosen cyclic
generators. By \eqref{eq:firstzero},
\eqref{eq:truncpoly} and \cite[Theorem~3.7 and Proposition~3.8]{Zheng}, their images form
the simple $\Z$-basis of $K_0(\mathcal C)$.
Hence the evaluation homomorphism is injective
and therefore an isomorphism.
\end{proof}

\section{Spectral characters and non-Noetherianity}

Using the spectral character associated with $z$,
we show that $K_0(\mathcal C)$ is non-Noetherian
and has infinite Krull dimension.

\subsection{The spectral character}

Let $\Z[(\mathbbm{k},+)]$ be the group ring of the additive group
of $\mathbbm{k}$, with standard basis $\{\e_\gamma:\gamma\in \mathbbm{k}\}$
and multiplication $\e_\gamma\e_\eta=\e_{\gamma+\eta}$.
Let $\mu_t=\{1,\omega,\ldots,\omega^{t-1}\}$ act on
$\Z[(\mathbbm{k},+)]$ by $\omega^\ell\cdot\e_\gamma
=\e_{\omega^\ell\gamma}$, and denote the invariant
subring by $\Z[(\mathbbm{k},+)]^{\mu_t}$.
For $V\in\mathcal C$ and $\gamma\in \mathbbm{k}$, put
$V_\gamma=\ker((z-\gamma\id_V)^{\dim_{\mathbbm{k}} V})$.

\begin{theorem}\label{thm:Phiquot}
The map $\Phi:K_0(\mathcal C)\to\Z[(\mathbbm{k},+)]$ defined by
\begin{equation}\label{eq:Phi}
\Phi([V])=\sum_{\gamma\in \mathbbm{k}}\dim_{\mathbbm{k}} V_\gamma\,\e_\gamma
\end{equation}
is a unital ring homomorphism, and induces a ring
isomorphism
\begin{equation}\label{eq:Phiquot}
K_0(\mathcal C)/\ker\Phi
\cong\Z\e_0+m\Z[(\mathbbm{k},+)]^{\mu_t}.
\end{equation}
\end{theorem}

\begin{proof}
Since morphisms in $\mathcal C$ commute with $z$,
every short exact sequence restricts to short exact
sequences of generalized $z$-eigenspaces as vector spaces.
Thus $\Phi$ is well defined and additive.

By \eqref{eq:tensor}, on $V_\gamma\otimes W_\eta$,
the operator $z-(\gamma+\eta)\id$ is the sum of the
commuting nilpotent operators
$(z-\gamma\id)\otimes1$ and $1\otimes(z-\eta\id)$,
and hence is nilpotent. If $\gamma+\eta\ne\rho$, then
$z-\rho\id$ is invertible on this summand, being a nonzero
scalar plus a nilpotent operator. The generalized
eigenspace decompositions of both factors therefore give
$(V\otimes W)_\rho=\bigoplus_{\gamma+\eta=\rho}V_\gamma\otimes W_\eta$,
which yields $\Phi([V][W])=\Phi([V])\Phi([W])$.
Moreover, $\Phi([\mathbbm{k}])=\e_0$.
Hence $\Phi$ is a unital ring homomorphism.

By \cite[Proposition~3.6 and Theorem~3.7]{Zheng} and the
spectral multiplicities established before
Lemma \ref{lem:spectral}, we have
\begin{equation}\label{eq:Phisimple}
\Phi([V_0(a,b)])=\left(\prod_i d_i\right)\e_0,
\qquad
\Phi([V_\lambda(a,b)])
=m\sum_{\gamma^t=\lambda}\e_\gamma
\quad(\lambda\ne0).
\end{equation}
Since the simple classes form a $\Z$-basis of
$K_0(\mathcal C)$, it follows that
\begin{equation}\label{eq:Phiimage}
\begin{aligned}
\operatorname{Im}\Phi
&=\Z\e_0\oplus\bigoplus_{\lambda\in \mathbbm{k}^\times}
m\Z\left(\sum_{\gamma^t=\lambda}\e_\gamma\right)\\
&=\Z\e_0+m\Z[(\mathbbm{k},+)]^{\mu_t},
\end{aligned}
\end{equation}
where the second equality follows from the fact that
the nonzero $\mu_t$-orbits in $\mathbbm{k}$ are precisely the sets
$\{\gamma\in \mathbbm{k}:\gamma^t=\lambda\}$ for
$\lambda\in \mathbbm{k}^\times$.
Thus \eqref{eq:Phiquot} follows from the first
isomorphism theorem.
\end{proof}

\begin{corollary}\label{cor:Phiquot}
The kernel of $\Phi$ is a prime ideal.
Moreover, $K_0(\mathcal C)$ and
$\Q\otimes_\Z K_0(\mathcal C)$ are not finitely
generated as algebras over $\Z$ and $\Q$,
respectively.
\end{corollary}

\begin{proof}
Since $(\mathbbm{k},+)$ is a torsion-free abelian group,
its group ring $\Z[(\mathbbm{k},+)]$ is an integral domain.
Indeed, the supports of any two nonzero elements
lie in a finitely generated free abelian subgroup,
whose group ring is a Laurent polynomial ring
over $\Z$. Thus $\operatorname{Im}\Phi$ is an
integral domain, and $\ker\Phi$ is prime.

Suppose that $\operatorname{Im}\Phi$ is finitely
generated as a $\Z$-algebra. Then the supports of
its generators lie in a finitely generated subgroup
$H$ of $(\mathbbm{k},+)$, so $\operatorname{Im}\Phi\subseteq\Z[H]$.
Since $(\mathbbm{k},+)$ is a nonzero divisible abelian group,
we have $H\ne \mathbbm{k}$. Choose $\gamma\in \mathbbm{k}\setminus H$.
By \eqref{eq:Phiimage},
\[
m\sum_{\ell=0}^{t-1}\e_{\omega^\ell\gamma}
\in\operatorname{Im}\Phi\setminus\Z[H],
\]
a contradiction. Hence $\operatorname{Im}\Phi$ is
not finitely generated as a $\Z$-algebra, and
neither is $K_0(\mathcal C)$.

Since $m$ is invertible in $\Q$ and the $\mu_t$-orbit sums
form a basis of the invariant group ring, extending
scalars to $\Q$ in \eqref{eq:Phiquot} gives
\begin{equation}\label{eq:Qquot}
\Q\otimes_\Z(K_0(\mathcal C)/\ker\Phi)
\cong\Q[(\mathbbm{k},+)]^{\mu_t}.
\end{equation}
The same argument over $\Q$ proves that
$\Q\otimes_\Z K_0(\mathcal C)$ is not finitely
generated as a $\Q$-algebra.
\end{proof}

\begin{remark}
Let $\lambda,\mu\in\mathbbm{k}^\times$, with $\nu_j$ as in
\eqref{eq:Uj}. With bars denoting classes in the quotient
\eqref{eq:Phiquot}, we have
\[
\overline{[V_\lambda(0,0)]}\,
\overline{[V_\mu(0,0)]}
=m\sum_{j:\nu_j\ne0}\overline{[V_{\nu_j}(0,0)]}
+nm\sum_{j:\nu_j=0}\overline{[\mathbbm{k}]}.
\]
Both sums run over $0\leq j<t$, retaining repeated values
of $\nu_j$ with multiplicity. The formula follows by
multiplying the orbit sums in \eqref{eq:Phisimple}.
\end{remark}

\subsection{Non-Noetherianity and Krull dimension}

We construct an infinite ascending chain of prime ideals
using the spectral character.

\begin{theorem}\label{thm:infinite}
The rings $K_0(\mathcal C)$ and
$\Q\otimes_\Z K_0(\mathcal C)$ are non-Noetherian
and have infinite Krull dimension.
\end{theorem}

\begin{proof}
Since $\mathbbm{k}$ is algebraically closed and $X^r-2$
is irreducible over $\Q$ for every positive integer
$r$ by Eisenstein's criterion, we have
$[\mathbbm{k}:\Q]=\infty$. Thus $[\mathbbm{k}:\Q(\omega)]=\infty$.

Choose elements $\gamma_1,\gamma_2,\ldots$ linearly
independent over $\Q(\omega)$ and put
\[
\Gamma_0=\{0\},\qquad
\Gamma_r=\sum_{h=1}^{r}\Q(\omega)\gamma_h
\quad(r\geq1).
\]
Then the $\Gamma_r$ form a strictly ascending chain
of $\mu_t$-stable additive subgroups of $\mathbbm{k}$.
Since each $\mathbbm{k}/\Gamma_r$ is a $\Q$-vector space,
it is torsion-free as an abelian group.

Let $I_r$ be the kernel of the composite ring
homomorphism
\[
K_0(\mathcal C)\xrightarrow{\Phi}
\Z[(\mathbbm{k},+)]\longrightarrow\Z[\mathbbm{k}/\Gamma_r],
\]
where the second map is induced by the natural
quotient map $\mathbbm{k}\to \mathbbm{k}/\Gamma_r$.
By the same argument as in the proof of
Corollary \ref{cor:Phiquot}, each $\Z[\mathbbm{k}/\Gamma_r]$
is an integral domain, so $I_r$ is a prime ideal.
Clearly, $I_r\subseteq I_{r+1}$.

By \eqref{eq:Phisimple}, the element
$[V_{\gamma_{r+1}^t}(0,0)]-n[\mathbbm{k}]$ belongs to
$I_{r+1}$, since $\omega^\ell\gamma_{r+1}
\in\Gamma_{r+1}$ for $0\leq\ell<t$.
However, it does not belong to $I_r$, since
$\omega^\ell\gamma_{r+1}\notin\Gamma_r$ and
the coefficient of the zero coset in its image
in $\Z[\mathbbm{k}/\Gamma_r]$ is $-n$.
Hence
\[
\ker\Phi=I_0\subsetneq I_1
\subsetneq I_2\subsetneq\cdots.
\]
This infinite strictly ascending chain shows that
$K_0(\mathcal C)$ is non-Noetherian, while its finite
initial segments show that its Krull dimension is infinite.
The same construction over $\Q$ gives a strictly ascending
chain of prime ideals, since the coefficient $-n$ of the
zero coset in the image of each witness remains nonzero.
Hence both conclusions also hold for $\Q\otimes_\Z K_0(\mathcal C)$.
\end{proof}

\begin{corollary}
The Green ring $r(\mathcal C)$ is non-Noetherian,
has infinite Krull dimension, and is not finitely
generated as a $\Z$-algebra.
\end{corollary}

\begin{proof}
The assertions follow from Corollary
\ref{cor:Phiquot}, Theorem \ref{thm:infinite},
and the natural surjective ring homomorphism
$r(\mathcal C)\twoheadrightarrow K_0(\mathcal C)$.
\end{proof}

\section{The radical of the Grothendieck ring}

In this section, we determine the nilradical of
$K_0(\mathcal C)$ and show that it coincides with
the Jacobson radical.

For a commutative ring $A$, denote its nilradical and
Jacobson radical by $\Nil(A)$ and $\Jac(A)$, respectively.
We use complexification only as an extension of the
coefficient ring, without assuming $\mathbbm{k}=\C$.

Let $\pi:T\to \mathbbm{k}\langle g\rangle$ be the Hopf algebra map
defined by $\pi(g)=g$ and $\pi(y_i)=0$, and put
$\bar\delta=(\pi\otimes\id)\delta$.
For $V\in\mathcal C$ and $a,b\in\Z/n\Z$ with $t\mid a$, put
\[
V(a,b)=\{v\in V:\bar\delta(v)=g^a\otimes v,\
gv=\xi^bv\}.
\]
By \cite[Theorem~4.2 and its proof]{Zheng} and the
Yetter-Drinfeld compatibility, we have
$V=\bigoplus_{\substack{0\leq a,b<n\\t\mid a}}V(a,b)$.

Let $H=\Z/m\Z\times\Z/n\Z$ and define the weight character
$\chi:K_0(\mathcal C)\to\Z[H]$ by
\begin{equation}\label{eq:chi}
\chi([V])=\sum_{\substack{0\leq a,b<n\\t\mid a}}
\dim_{\mathbbm{k}} V(a,b)\,\e_{(a/t,b)}.
\end{equation}
Since the weight decompositions are preserved by
morphisms and the weights add under tensor products,
$\chi$ is a unital ring homomorphism.
By \eqref{eq:coact} and \eqref{eq:gweight},
\begin{equation}\label{eq:chi0}
\chi([V_0(a,b)])
=\sum_{0\leq r_i<d_i}
\e_{(a/t-\sum_i r_im_i,\,
b-\sum_i r_im_i/m_0)}.
\end{equation}
In particular,
\begin{equation}\label{eq:chigens}
\chi([L])=\e_{(-m_0,1)},\qquad
\chi([X_i])=\e_{(m_i,0)}
+\chi([L])^{-m_i/m_0}\e_{(-m_i,0)}.
\end{equation}

We first determine the nilradical of the truncated
Grothendieck subring $R_0$.

\begin{proposition}\label{prop:Nil0}
The nilradical of $R_0$ is given by
\begin{equation}\label{eq:Nil0}
\Nil(R_0)=\ker(\chi|_{R_0}),\qquad
\Nil(\C\otimes_\Z R_0)=\C\otimes_\Z\Nil(R_0).
\end{equation}
Its nilpotency index is $1+\#\{i:e_i>1\}$,
with the convention that the zero ideal has index one.
\end{proposition}

\begin{proof}
By Theorem \ref{thm:R0} and the Chinese remainder theorem,
\begin{equation}\label{eq:Cdecomp}
\C\otimes_\Z R_0
\cong\prod_{\zeta^n=1}
\left(\C[X_i:e_i>1]/(G_i(\zeta,X_i):e_i>1)\right).
\end{equation}

By induction using \eqref{eq:F}, for a Laurent
indeterminate $u$, we have
\[
F_{i,d_i}\left(\zeta,u+\frac{\zeta^{-m_i/m_0}}u\right)
=\sum_{r=0}^{d_i-1}
\zeta^{-rm_i/m_0}u^{d_i-1-2r}.
\]
Substituting this into \eqref{eq:G} gives
\begin{align*}
G_i\left(\zeta,u+\frac{\zeta^{-m_i/m_0}}u\right)
&=(u^{e_i}-1)(1-\zeta^{-e_im_i/m_0}u^{-e_i})\\
&=\prod_{\rho^{e_i}=1}
\left(u+\frac{\zeta^{-m_i/m_0}}u
-\rho-\frac{\zeta^{-m_i/m_0}}{\rho}\right).
\end{align*}
Since the substitution
$X_i\mapsto u+\zeta^{-m_i/m_0}/u$ is injective,
we obtain
\begin{equation}\label{eq:Gfactor}
G_i(\zeta,X_i)
=\prod_{\rho^{e_i}=1}
\left(X_i-\rho-\frac{\zeta^{-m_i/m_0}}{\rho}\right).
\end{equation}
Two labels $\rho,\rho'$ determine the same root
if and only if $\rho=\rho'$ or
$\rho\rho'=\zeta^{-m_i/m_0}$.
By the choice of $\xi$, the common root
$\xi^{e_im_i/m_0}=\omega$ has order $t$.
Hence $\gcd(e_im_i/m_0,n)=n/t=m$, so all roots
are simple if $\zeta^m\ne1$.
If $\zeta^m=1$, the distinct roots correspond to
the orbits of the involution
$\rho\mapsto\zeta^{-m_i/m_0}/\rho$
on the $e_i$th roots of unity.
In particular, every root has multiplicity at most two.

The group $H$ is the internal direct sum of the
cyclic groups generated by $(-m_0,1)$ and
$(m_i,0)$ for $e_i>1$, of orders $n$ and $e_i$,
respectively. Indeed, directness follows by comparing
the second coordinate and using the fraction properties.
Thus the complex-valued group characters of $H$
are parametrized by $\zeta^n=1$ and
$\rho_i^{e_i}=1$. By \eqref{eq:chigens}, their
evaluations on the generators of $R_0$ are
\begin{equation}\label{eq:evaluations}
[L]\longmapsto\zeta,\qquad
[X_i]\longmapsto
\rho_i+\frac{\zeta^{-m_i/m_0}}{\rho_i}.
\end{equation}
By \eqref{eq:Cdecomp} and \eqref{eq:Gfactor},
these evaluations account for all maximal ideals
of $\C\otimes_\Z R_0$. Since the group characters
separate the elements of $\C[H]$, we have
\[
\ker(\id_\C\otimes\chi|_{R_0})
=\Jac(\C\otimes_\Z R_0)
=\Nil(\C\otimes_\Z R_0),
\]
where the last equality follows from finite
dimensionality.
Since $R_0$ and $\Z[H]$ embed in their complexifications,
restricting this equality to $R_0$ gives
$\Nil(R_0)=\ker(\chi|_{R_0})$.
Flatness of $\C$ over $\Z$ identifies the kernel of
$\id_\C\otimes\chi|_{R_0}$ with
$\C\otimes_\Z\ker(\chi|_{R_0})$, proving the second
equality in \eqref{eq:Nil0}.

By \eqref{eq:Gfactor}, each local factor of
\eqref{eq:Cdecomp} is isomorphic to
\begin{equation}\label{eq:local}
\C[\varepsilon_i:i\in J]/(\varepsilon_i^2:i\in J),
\qquad J\subseteq\{i:e_i>1\},
\end{equation}
where $J$ consists of the indices at which a
double root has been chosen.
Its radical has nilpotency index $|J|+1$, since
$\prod_{i\in J}\varepsilon_i\ne0$ whereas every
product of $|J|+1$ radical elements vanishes.

Take $\zeta$ to be a primitive $m$th root of unity.
For each $e_i>1$, the element $\zeta^{-m_i/m_0}$
has order $e_i$. Hence the distinct labels
$1$ and $\zeta^{-m_i/m_0}$ in \eqref{eq:Gfactor}
give the same root $1+\zeta^{-m_i/m_0}$.
Thus a double root can be chosen independently
for every $i$ with $e_i>1$.
Consequently, the nilpotency index of
$\Nil(\C\otimes_\Z R_0)$ is $1+\#\{i:e_i>1\}$.

By \eqref{eq:Nil0}, extension of scalars sends each power
of $\Nil(R_0)$ to the corresponding power of
$\Nil(\C\otimes_\Z R_0)$. These powers are subgroups
of the torsion-free group $R_0$, so they vanish exactly
when their complexifications vanish. Thus the integral
and complex nilpotency indices coincide.
\end{proof}

To determine the nilradical of the full ring, we combine
the weight character with the spectral character.

For $c\in\Z/m\Z$, put
\[
V^{[c]}=\bigoplus_{\substack{0\leq a,b<n,\ t\mid a\\
a/t-bm_0\equiv c\pmod m}}V(a,b).
\]
By \eqref{eq:z} and \eqref{eq:zc}, $z$ maps $V(a,b)$
into $V(a,b-e_1m_1/m_0)$. It therefore preserves each
$V^{[c]}$, since $m\mid e_1m_1$.
Put $V^{[c]}_\gamma=V^{[c]}\cap V_\gamma$ and define
the joint character
$\Psi:K_0(\mathcal C)\to\Z[(\Z/m\Z)\times(\mathbbm{k},+)]$ by
\begin{equation}\label{eq:Psi}
\Psi([V])=\sum_{c\in\Z/m\Z}\sum_{\gamma\in \mathbbm{k}}
\dim_{\mathbbm{k}} V^{[c]}_\gamma\,\e_{(c,\gamma)}.
\end{equation}
The decomposition $V=\bigoplus_c V^{[c]}$ is functorial,
and $z$ preserves each summand. Hence the generalized
$z$-eigenspace decompositions are exact in short exact
sequences. Since the indices $c$ and the spectral
parameters add under tensor products, the same argument
as in the proof of Theorem \ref{thm:Phiquot} shows that
$\Psi$ is a unital ring homomorphism. We write
$\ker(\chi,\Psi)$ for the kernel of the ring homomorphism
$x\mapsto(\chi(x),\Psi(x))$, where $x\in K_0(\mathcal C)$.

\begin{theorem}\label{thm:nil}
The nilradical of $K_0(\mathcal C)$ is given by
\begin{equation}\label{eq:nilmain}
\begin{aligned}
\Nil(K_0(\mathcal C))
&=\ker(\chi,\Psi)\\
&=\ker(\chi|_{R_0})\oplus
\bigoplus_{\lambda\in \mathbbm{k}^\times}\ker(\Psi|_{R_\lambda}).
\end{aligned}
\end{equation}
Moreover, $\Nil(K_0(\mathcal C))^r=\Nil(R_0)^r$
for every $r\geq2$, and its nilpotency index is
$1+\#\{i:e_i>1\}$.
\end{theorem}

\begin{proof}
By \eqref{eq:coact}, \eqref{eq:zc} and
\eqref{eq:gweight}, every PBW basis vector of
$V_0(a,b)$ or $V_\lambda(a,b)$ has the same index
$a/t-bm_0$ in $\Z/m\Z$. Hence \eqref{eq:Phisimple}
gives
\begin{align}
\Psi([V_0(a,b)])
&=\left(\prod_i d_i\right)\e_{(a/t-bm_0,0)},
\label{eq:Psi0}\\
\Psi([V_\lambda(a,b)])
&=m\sum_{\gamma^t=\lambda}\e_{(a/t-bm_0,\gamma)},
\qquad \lambda\ne0.
\label{eq:Psilambda}
\end{align}
By \eqref{eq:Psilambda}, for $\lambda\ne0$,
$N_\lambda:=\ker(\Psi|_{R_\lambda})$ has a free
$\Z$-basis
\begin{equation}\label{eq:Nbasis}
[V_\lambda(a,b)]-[V_\lambda(tc,0)],
\qquad c\equiv a/t-bm_0\pmod m,
\end{equation}
where $0\leq c<m$ and the modules range over distinct
isomorphism classes other than the chosen representatives
$V_\lambda(tc,0)$.

Moreover, the projected weights of the PBW basis
vectors of $V_\lambda(a,b)$ are
\[
\left(a/t-\sum_i r_im_i,\,
b-\frac{\ell e_1m_1+\sum_i r_im_i}{m_0}\right),
\qquad 0\leq\ell<t,\quad 0\leq r_i<e_i.
\]
By \eqref{eq:weights}, these $n$ weights are distinct
and exhaust all pairs $(c,d)\in H$ satisfying
$c-m_0d\equiv a/t-bm_0\pmod m$. Thus
\begin{equation}\label{eq:chisimplified}
\chi([V_\lambda(a,b)])
=\sum_{\substack{(c,d)\in H\\
c-m_0d\equiv a/t-bm_0\pmod m}}\e_{(c,d)}.
\end{equation}
In particular, $\chi(N_\lambda)=0$.

We now show that
\begin{equation}\label{eq:N}
N:=\Nil(R_0)\oplus
\bigoplus_{\lambda\in \mathbbm{k}^\times}N_\lambda
=\ker(\chi,\Psi).
\end{equation}
Let $u=u_0+\sum_{\lambda\ne0}u_\lambda$
belong to $\ker(\chi,\Psi)$ according to
\eqref{eq:Rdecomp}.
Since the images of distinct spectral components under
$\Psi$ have disjoint supports in the second coordinate
by \eqref{eq:Psi0} and \eqref{eq:Psilambda},
we have $u_\lambda\in N_\lambda$ for every
$\lambda\ne0$. As $\chi(N_\lambda)=0$, it follows
that $\chi(u_0)=0$, and hence $u_0\in\Nil(R_0)$
by Proposition \ref{prop:Nil0}.

Conversely, each $N_\lambda$ is annihilated by both
characters. On $R_0$, the character $\Psi$ is obtained
from $\chi$ by the group-ring homomorphism
$\e_{(c,d)}\mapsto\e_{(c-m_0d,0)}$.
Thus $\Nil(R_0)$ is also annihilated by both characters.
This proves \eqref{eq:N}; in particular, $N$ is an ideal.

Both $\Z[H]$ and $\Z[(\Z/m\Z)\times(\mathbbm{k},+)]$ are
reduced, since every element belongs to a group ring
of the form $\Z[G\times\Z^r]$, where $G$ is finite
abelian, whose complexification is a finite product
of Laurent polynomial rings over $\C$.
Hence $\Nil(K_0(\mathcal C))\subseteq N$.

To prove the reverse inclusion, we establish
\begin{equation}\label{eq:ann}
N_\lambda R_\mu=0,\qquad
\Nil(R_0)R_\lambda=0,
\qquad \lambda,\mu\ne0.
\end{equation}

For the first equality, consider the product
$[V_\lambda(a,b)][V_\mu(a',b')]$.
We claim that it depends on the types only through
$a/t+a'/t-(b+b')m_0\pmod m$.

If $\nu_j\ne0$, all the types in \eqref{eq:nonzero}
have this fixed difference invariant, and their second
parameters run through all residues modulo $m$ by
the fraction properties. Hence, by \eqref{eq:bmodm},
the contribution of this component is
\begin{equation}\label{eq:cycsym}
\sum_{r=0}^{m-1}
[V_{\nu_j}(a+a'-t(b+b')m_0+trm_0,r)].
\end{equation}
If $\nu_j=0$, the types indexed by $(\ell,\ssb)$
in \eqref{eq:zeroformula} run through all $n$ types
with the same difference invariant by \eqref{eq:weights}.
Their multiplicities are determined by the first zeros
of the corresponding types. Thus this contribution
also depends only on the stated invariant.
The first equality in \eqref{eq:ann} now follows
from \eqref{eq:Nbasis}.

For the second equality, consider the surjective
additive homomorphism
\[
f_\lambda:\Z[H]\longrightarrow R_\lambda,\qquad
\e_{(a/t,b)}\longmapsto[V_\lambda(a,b)].
\]
Comparing Theorem \ref{thm:mixed} with \eqref{eq:chi0}
gives
\begin{equation}\label{eq:fmodule}
uf_\lambda(v)=f_\lambda(\chi(u)v),
\qquad u\in R_0,\quad v\in\Z[H].
\end{equation}
Since $\chi(\Nil(R_0))=0$ and $f_\lambda$ is
surjective, the second equality in \eqref{eq:ann}
follows.

Consequently, $N^2=\Nil(R_0)^2$, and induction gives
$N^r=\Nil(R_0)^r$ for every $r\geq2$.
By Proposition \ref{prop:Nil0}, $N$ is nilpotent,
so $N\subseteq\Nil(K_0(\mathcal C))$.
Together with \eqref{eq:N}, this proves
\eqref{eq:nilmain}.

Put $D=1+\#\{i:e_i>1\}$. If $m>1$, then $D\geq2$,
and Proposition \ref{prop:Nil0} gives $N^D=\Nil(R_0)^D=0$
and $0\ne\Nil(R_0)^{D-1}\subseteq N^{D-1}$.
Thus the nilpotency index of $N$ is $D$.
If $m=1$, then $\Nil(R_0)=0$, and by \eqref{eq:iso}
there is a unique cyclic simple
isomorphism class for each $\lambda\ne0$.
Hence $N_\lambda=0$ for every $\lambda\ne0$,
and $N=0$ has nilpotency index one.
\end{proof}

As a consequence, we determine the Jacobson radical
of the Grothendieck ring.

\begin{corollary}\label{cor:Jac}
The Jacobson radical and nilradical of $K_0(\mathcal C)$
coincide, that is,
\begin{equation}\label{eq:Jacmain}
\Jac(K_0(\mathcal C))
=\Nil(K_0(\mathcal C))
=\ker(\chi,\Psi).
\end{equation}
Moreover,
\[
\Jac(\C\otimes_\Z K_0(\mathcal C))
=\Nil(\C\otimes_\Z K_0(\mathcal C))
=\C\otimes_\Z\Nil(K_0(\mathcal C)).
\]
\end{corollary}

\begin{proof}
Let $u\notin\Nil(K_0(\mathcal C))$.
By Theorem \ref{thm:nil}, at least one of $\chi(u)$
and $\Psi(u)$ is nonzero. Its support lies in a subgroup
$G\times\Gamma$, where $G$ is finite abelian and
$\Gamma$ is a finitely generated free abelian group.

Choose a prime $p$ not dividing $|G|$ such that
the reduction of this element modulo $p$ is nonzero.
Since $\overline{\mathbb F}_p[G\times\Gamma]$
is a finite product of Laurent polynomial rings
over the infinite field $\overline{\mathbb F}_p$,
there exists a group character
$G\times\Gamma\to\overline{\mathbb F}_p^\times$
under which this element has nonzero image.
Since $\overline{\mathbb F}_p^\times$ is divisible,
it is an injective abelian group
\cite[Lemma~15.55.1, Tag~01D7]{Stacks}.
Hence this character extends to the entire underlying group.

Composing the induced group-ring homomorphism
with $\chi$ or $\Psi$ gives a unital ring homomorphism
$K_0(\mathcal C)\to\overline{\mathbb F}_p$
which does not annihilate $u$.
Its image is a field, since every nonzero element
of $\overline{\mathbb F}_p$ has finite multiplicative
order. Hence its kernel is a maximal ideal not
containing $u$. This proves
$\Jac(K_0(\mathcal C))\subseteq\Nil(K_0(\mathcal C))$,
and the reverse inclusion always holds.

For the complexification, flatness and \eqref{eq:nilmain}
show that the kernel of the extended pair of characters
is $\C\otimes_\Z\Nil(K_0(\mathcal C))$, which is nilpotent.
The same separation argument, using the divisibility
of $\C^\times$ and without reduction modulo $p$,
separates every element outside this kernel by a
$\C$-algebra homomorphism onto $\C$.
The last assertion follows.
\end{proof}

By \eqref{eq:Jacmain}, the reduced quotient of the
Grothendieck ring is
$K_0(\mathcal C)/\Jac(K_0(\mathcal C)) \cong\operatorname{Im}(\chi,\Psi)$.

We further determine the ranks of the radical components
in \eqref{eq:nilmain}.

\begin{proposition}\label{prop:rank0}
The ranks of the radical components are given by
\begin{align}
\rank_\Z\Nil(R_0)
&=m^2-m\prod_{i=1}^{\theta}\frac{e_i+1}{2},
\label{eq:rank0}\\
\rank_\Z N_\lambda
&=m\left(\prod_{i=1}^{\theta}\frac{e_i+1}{2}-1\right),
\qquad \lambda\ne0.
\label{eq:ranklambda}
\end{align}
In particular, if $m>1$, the Jacobson radical of
$K_0(\mathcal C)$ is a free abelian group of rank $|\mathbbm{k}|$.
\end{proposition}

\begin{proof}
By \eqref{eq:evaluations}, the dimension of the reduced
quotient of $\C\otimes_\Z R_0$ equals the number of
distinct evaluations. For each of the $n-m$ values
of $\zeta$ satisfying $\zeta^n=1$ and $\zeta^m\ne1$,
there are exactly $m$ distinct evaluations by
\eqref{eq:Gfactor}.

Write $\mu_d(\C)=\{\zeta\in\C:\zeta^d=1\}$ for
$d\geq1$. The map
\[
\mu_m(\C)\longrightarrow\prod_{i=1}^{\theta}\mu_{e_i}(\C),
\qquad
\zeta\longmapsto(\zeta^{-m_i/m_0})_{i=1}^{\theta}
\]
is bijective. Indeed, its kernel is trivial because
$\gcd(m_1/m_0,\ldots,m_\theta/m_0)=1$, and both
groups have order $m=\prod_i e_i$.

For each $i$, the total number of orbits of the
involutions $\rho\mapsto\eta/\rho$ on the $e_i$th roots
of unity, summed over $\eta^{e_i}=1$, is
\[
\frac12\sum_{\eta^{e_i}=1}
\left(e_i+\#\{\rho:\rho^{e_i}=1,\ \rho^2=\eta\}\right)
=\frac{e_i^2+e_i}{2}.
\]
Thus
\[
\dim_\C\big((\C\otimes_\Z R_0)/
\Nil(\C\otimes_\Z R_0)\big)
=m(n-m)+m\prod_i\frac{e_i+1}{2}.
\]
Since $\rank_\Z R_0=nm$, subtracting this dimension
gives \eqref{eq:rank0} by \eqref{eq:Nil0}.

For $\lambda\ne0$, by \eqref{eq:bmodm} and
$\gcd(m,m_0)=1$, the type labels, after reducing $b$
modulo $m$, are parametrized by
$(a/t,bm_0)\in(\Z/m\Z)^2$.
By \eqref{eq:firstzero}, the change of standard element
in the $i$th direction induces the transformation
$(a/t,bm_0)\longmapsto (-bm_0-m_i,-a/t-m_i)\pmod{e_i}$,
leaving the other directions unchanged.
This is an involution on the $e_i^2$ local pairs,
with exactly $e_i$ fixed points, corresponding to
$d_i=e_i$.
By \eqref{eq:iso}, the cyclic simple isomorphism classes
are precisely the orbits under these independent
involutions. Hence
\[
\rank_\Z R_\lambda
=\prod_i\frac{e_i^2+e_i}{2}
=m\prod_i\frac{e_i+1}{2}.
\]
Since $\rank_\Z\operatorname{Im}(\Psi|_{R_\lambda})=m$
by \eqref{eq:Psilambda}, subtraction gives
\eqref{eq:ranklambda}.

The groups $N_\lambda$ are free by \eqref{eq:Nbasis},
and $\Nil(R_0)$ is a subgroup of the free abelian group
$R_0$ of finite rank. If $m>1$, \eqref{eq:ranklambda}
gives the same positive finite rank for every $N_\lambda$.
Thus the direct sum in \eqref{eq:nilmain} is free of rank
$|\mathbbm{k}^\times|=|\mathbbm{k}|$, since $\mathbbm{k}$ is infinite.
The claim follows from \eqref{eq:Jacmain}.
\end{proof}

\begin{example}\label{ex:two}
Let $m=n=2$, $t=1$, $\theta=1$ and $m_1=m_0=1$.
Then $e_1=2$, $q_1=-1$, and
\[
R_0\cong\Z[L,X_1]/(L^2-1,\ X_1^2-2-2L).
\]
Consequently,
$\C\otimes_\Z R_0\cong
\C\times\C\times\C[\varepsilon]/(\varepsilon^2)$.
The distinct evaluations are
$(L,X_1)=(1,2),(1,-2),(-1,0)$, giving
$\Nil(R_0)=\Z([L]-1)[X_1]$.

For every $\lambda\ne0$, there are three cyclic simple
isomorphism classes represented by $V_\lambda(0,0)$,
$V_\lambda(1,0)$ and $V_\lambda(0,1)$.
By \eqref{eq:Nbasis},
$N_\lambda=\Z\big( [V_\lambda(1,0)]-[V_\lambda(0,1)]\big)$.
Therefore
\[
\begin{aligned}
\Jac(K_0(\mathcal C))&=\Z([L]-1)[X_1]\\
&\oplus\bigoplus_{\lambda\in \mathbbm{k}^\times}
\Z\big([V_\lambda(1,0)]-[V_\lambda(0,1)]\big).
\end{aligned}
\]
Thus the radical has rank $|\mathbbm{k}|$ and,
by Theorem \ref{thm:nil}, nilpotency index two.
\end{example}

\section*{Acknowledgements}
The author is supported by the National Natural Science
Foundation of China (NSFC, Grant No.~12201164).

\end{document}